\documentclass[11pt]{amsart}

\usepackage{amssymb}
\usepackage{mathrsfs}
\usepackage{amscd}
\usepackage{amsmath, amssymb}
\usepackage{amsfonts}
\usepackage[colorlinks,linkcolor=blue,citecolor=blue, pdfstartview=FitH]{hyperref}
\usepackage[all]{xy}

\numberwithin{equation}{section}

\theoremstyle{plain}
\newtheorem{thm}{Theorem}[section]
\newtheorem{theorem}[thm]{Theorem}
\newtheorem{lemma}[thm]{Lemma}
\newtheorem{corollary}[thm]{Corollary}
\newtheorem{proposition}[thm]{Proposition}

\theoremstyle{definition}

\newtheorem{question}[thm]{Question}

\newtheorem{remark}[thm]{Remark}

\newtheorem{definition}[thm]{Definition}

\newtheorem{example}[thm]{Example}

\newtheorem{defn-thm}[thm]{Definition-Theorem}

\newcommand{\im}{{ \mathrm{im}\,}}

\newcommand{\C}{{ \mathbb{C} }}

\newcommand{\p}{{ \partial }}
\newcommand{\pb}{{ \bar{\p} }}

\begin{document}

\title{Real analyticity of Bott-Chern jump loci}
\author{Wei Xia}
\address{Wei Xia, Mathematical Science Research Center, Chongqing University of
Technology, Chongqing, P.R.China, 400054.} \email{xiawei@cqut.edu.cn,
xiaweiwei3@126.com}

\thanks{This work was partially supported by the Special Project of Chongqing Municipal Science and Technology Bureau [Grant Number 2025CCZ015].}
\date{\today}

\begin{abstract}
We study the Bott--Chern cohomology jump loci in the parameter space of a
holomorphic deformation of compact complex manifolds. We prove that each
individual Bott--Chern jump locus is a real analytic subset, in two ways:
through the jumping formulas for the Bott--Chern and Aeppli cohomology, and
through Yeung's semi-continuity theorem for real analytic families of elliptic
operators. As consequences, the non-K\"ahlerness degrees are upper
semi-continuous in the real analytic Zariski topology, and the locus of fibers
satisfying the $\p\pb$-lemma is real analytic Zariski open. Finally, we compute
explicitly all the nontrivial Bott--Chern jump loci of the Kuranishi family of
the Iwasawa manifold.
\end{abstract}

\maketitle

\section{Introduction}

Let $\pi: (\mathcal{X}, X)\to (B,0)$ be a complex analytic family of compact
complex manifolds such that for each $t\in B$ the complex structure on
$X_t:=\pi^{-1}(t)$ is represented by a Beltrami differential
$\phi(t)\in A^{0,1}(X,T_X^{1,0})$. Here and throughout this paper, we will
always assume $B$ is a polydisc with sufficiently small radius and the
reference fiber $X_0$ is denoted by $X$ unless otherwise stated. The
Bott--Chern cohomology and the Aeppli cohomology of a compact complex manifold
are defined by
\[
H^{p,q}_{BC}(X) := \frac{\ker d \cap A^{p,q}(X)}{\im \p\pb \cap A^{p,q}(X)},
\qquad
H^{p,q}_{A}(X) := \frac{\ker \p\pb \cap A^{p,q}(X)}{(\im \p+ \im \pb) \cap A^{p,q}(X)},
\]
see \cite{Ang13,AT13,AT15b,ADT16,RZ24,Sch07} and \cite{Pop15,PT20} for some
recent works. We set $h^{p,q}_{\mathrm{BC}}(X_t):=\dim_{\mathbb C}H^{p,q}_{BC}(X_t)$
and $h^{p,q}_{\mathrm{A}}(X_t):=\dim_{\mathbb C}H^{p,q}_{A}(X_t)$. These
numbers are important invariants measuring the non-K\"ahlerness of $X_t$, and
one of the most basic questions in deformation theory is how they vary with
$t$.

For the Dolbeault numbers, the situation is classical: Grauert's
direct image theorem \cite{Gra60} (see also \cite{KS58,Siu71}) implies that
they are upper semi-continuous in $t$, or equivalently, that the jump loci
$\{t\in B:\dim H^q(X_t,\Omega^p_{X_t})\geq d\}$ are (complex) analytic subsets
of $B$. It is then natural to ask the same question for the Bott--Chern numbers. A
fundamental reason that the classical arguments fail here is that the
Bott--Chern cohomology is not the cohomology of a coherent sheaf on
$\mathcal X$ flat over $B$, so Grauert's direct image theorem does not
apply. In general the Bott--Chern and Aeppli numbers are not topological invariants
and may jump in a nontrivial way \cite{Nak75,Ang13,AK17a,AK17b,LY15}.

Recall that the \emph{analytic Zariski
topology} on $B$ is the topology whose closed sets are the zero loci of
holomorphic functions on $B$.
\begin{question}\label{question-jump-loci}
Let $\pi: (\mathcal{X}, X)\to (B,0)$ be a holomorphic deformation of a compact
complex manifold $X$. For a fixed bidegree $(p,q)$ and an integer $l$, the
\emph{Bott--Chern cohomology jump locus} of $\pi$ is defined by
\begin{equation}\label{eq-jump-locus}
J^{p,q}_{\mathrm{BC},l}(\pi):=\{t\in B\mid h^{p,q}_{\mathrm{BC}}(X_t)\geq l\}.
\end{equation}
If $h^{p,q}_{\mathrm{BC}}(X_t)$ does not depend on $t$, we say that the
Bott--Chern cohomology jump locus is \emph{trivial} for $(p,q)$, in which
case $J^{p,q}_{\mathrm{BC},l}(\pi)$ is $B$ or $\emptyset$.
\begin{enumerate}
\item\label{item-RZ} (Rao--Zhang \cite[Question~5.7]{RZ22}) Is the function
$t\mapsto h^{p,q}_{\mathrm{BC}}(X_t)$ upper semi-continuous with respect to
the analytic Zariski topology, i.e., is each $J^{p,q}_{\mathrm{BC},l}(\pi)$
an analytic subset of $B$?
\item\label{item-ddbar-open} (Rao--Zhang \cite[Question~5.12]{RZ22};
Xia \cite[p.~2]{Xia19dBC}) Is the locus
$\{t\in B: X_t~\text{satisfies the $\p\pb$-lemma}\}$ open in the analytic
Zariski topology? By the numerical criterion of Angella--Tomassini
\cite[Theorems~A and B]{AT13}, this locus is the complement of
$\bigcup_k\{t\in B:\Delta^k(X_t)\geq 1\}$, a finite union of finite
intersections of the jump loci in \eqref{eq-jump-locus}.
\end{enumerate}
We remark that part (\ref{item-ddbar-open}) is previously known to hold in
the Euclidean topology: satisfying the $\p\pb$-lemma is stable under small
deformations of the complex structure \cite{Wu06,AT13}. The point of the question is the stronger Zariski
openness, that is, whether the complement of the $\p\pb$-lemma locus is a
proper analytic subset of $B$. Stability of weaker lemmata has also been
studied: the $(n-1,n)$-th strong $\p\pb$-lemma is open under deformations
\cite{AU17}, whereas the $(n-1,n)$-th weak $\p\pb$-lemma is not
\cite[Example~3.7]{UV15}.
By the Bott--Chern--Aeppli duality
$h^{p,q}_{\mathrm{A}}(X_t)=h^{n-q,n-p}_{\mathrm{BC}}(X_t)$, the Aeppli
analogue of part (\ref{item-RZ}) is equivalent to part (\ref{item-RZ}) itself.
\end{question}

Concerning part (\ref{item-ddbar-open}), Bingener had already proved a real
analytic openness theorem in a different terminology\footnote{I am grateful to Sheng Rao for sharing this observation to me.}. For a proper smooth family
over a real analytic space, his Theorem (6.5) states that the locus of
pseudo-K\"ahler fibers is Zariski open, that is, its complement is a closed real
analytic subset \cite[Definition~(6.4) and Theorem~(6.5), p.~533]{Bin83}. For a
compact complex manifold, the pseudo-K\"ahler condition is equivalent to the
$\p\pb$-lemma. Indeed, it encodes degeneration at $E_1$ of the Fr\"olicher
spectral sequence together with the purity condition
\[
F^pH^k(X;\mathbb C)\oplus
\overline{F^{k-p+1}H^k(X;\mathbb C)}=H^k(X;\mathbb C)
\]
for the Hodge filtration and its conjugate. By
\cite[Proposition~5.17]{DGMS75}, these conditions characterize the $\p\pb$-lemma.
Bingener's Proposition~(2.9) also establishes
the corresponding $\p\pb$-lemma in his algebraic setting
\cite[Proposition~(2.9)]{Bin83}. Thus his Theorem~(6.5) says precisely that the
complement of the $\p\pb$-lemma locus is real analytic, although it is not
formulated in terms of Bott--Chern/Aeppli cohomology or non-K\"ahlerness degrees.

On the other hand, cohomology jump loci have been studied intensively in
algebraic geometry and topology. In the generic vanishing theory of
Green--Lazarsfeld, one considers the jump loci
\[
\Sigma^i_m(X):=\{L\in\mathrm{Pic}^0(X)\mid \dim H^i(X,L)\geq m\},
\]
which are algebraic subsets of $\mathrm{Pic}^0(X)$, every irreducible component
of which is a translate of a subtorus \cite{GL87,GL91,Sim92,BW15b,Suc16}. In the general
analytic setting, Bingener and Flenner studied constructible and
quasiconstructible sheaves on real and complex analytic spaces \cite{BF84}, and
gave criteria for constructibility and Zariski openness of loci defined by
properties of local-ring maps in analytic families \cite{BF93}. Their results,
however, concern sheaf-theoretic and local properties of analytic mappings,
while the $\p\pb$-lemma for a compact fiber is instead a global cohomological
condition, so those criteria do not apply here. The deformation openness and
closedness of classes of compact complex manifolds defined by cohomological
properties, notably the $\p\pb$-manifolds, has been systematically reviewed
by Popovici \cite{Pop14}.

The computations of Angella \cite{Ang13} on Bott--Chern cohomology for the Kuranishi family of the Iwasawa manifold already implicitly suggested that part \ref{item-RZ} may have a negative answer\footnote{I am grateful to Xuanming Ye for pointing this out to me.} (see Section \ref{sec-iwasawa} for explicit computations of $J^{p,q}_{\mathrm{BC},l}(\pi)$ in this case).

Nevertheless, in this paper, we show that once the problem is phrased in the real analytic
category --- which is the natural category here --- the Bott--Chern jump loci
satisfy an analogue of the classical semi-continuity theorem. Recall that the
\emph{real analytic Zariski topology} on $B$ is the topology whose closed sets
are the zero loci of real analytic functions in $(t,\bar t)$. Our main
result, which answers Question \ref{question-jump-loci}(\ref{item-RZ}) in the
real analytic category, is the following
\begin{theorem}[=Theorem \ref{thm-real-analytic-BC-jump-locus}]\label{thm-real-analytic-BC-jump-locus-0}
Let $\pi: (\mathcal{X}, X)\to (B,0)$ be a holomorphic deformation of the
compact complex manifold $X$. Then for each $(p,q)$ and each $l$,
$J^{p,q}_{\mathrm{BC},l}(\pi)$ is a real analytic subset of $B$.
\end{theorem}
We give two proofs of Theorem \ref{thm-real-analytic-BC-jump-locus-0}. The
first one is based on the jumping formulas for the Bott--Chern and Aeppli
cohomology proved in this paper (Theorem \ref{thm-BCandA-jump-formula}), which
express the jumps $h^{p,q}_{\mathrm{BC}}(X)-h^{p,q}_{\mathrm{BC}}(X_t)$ as sums
of the invariants $v^{p,q}_{BC,t}$ and $v^{p,q}_{A,t}$; these invariants count,
in a precise sense, the harmonic classes whose canonical real analytic
Bott--Chern/Aeppli deformations fail to be unobstructed at $t$ (see Sections 3
and 4, which extend the deformation theory of \cite{Xia19dBC,HX25} from the
holomorphic to the real analytic category). In a different direction, Lin--Ye
\cite{LinYe23} constructed Dolbeault-type cohomology groups for infinitesimal
deformations using sheaves of smooth functions that are real analytic along the
base, and used them to describe higher-order Kodaira--Spencer maps and
obstruction formulas. We show that both invariants are
lower semi-continuous in the real analytic Zariski topology (Proposition
\ref{Prop-upper-continuous-vw}), and the theorem follows since sublevel sets of
lower semi-continuous integer-valued functions are closed. The second proof is
more direct and shows that Theorem \ref{thm-real-analytic-BC-jump-locus-0} is
an instance of Yeung's semi-continuity theorem for real analytic families of
nonnegative self-adjoint elliptic operators \cite[Theorem~1]{Yeu23}: by means of the extension operator $\rho_t$, the
Bott--Chern cohomology of $X_t$ is identified with the kernel of a transported
Bott--Chern Laplacian whose coefficients depend real analytically on
$(t,\bar t)$.

As an application of Theorem \ref{thm-real-analytic-BC-jump-locus-0}, we
consider the non-K\"ahlerness degrees
\[
\Delta^k(X_t):=h^k_{BC}(X_t)+h^k_A(X_t)-2b_k(X),
\qquad 0\leq k\leq 2n,
\]
introduced by Angella--Tomassini \cite{AT13} and studied further in
\cite{ATV19}; here $b_k(X)$ denotes the $k$-th Betti number, which is constant
in the family. By the numerical criterion of Angella--Tomassini \cite[Theorems~A
and B]{AT13}, the degrees are nonnegative and $X_t$ satisfies the $\p\pb$-lemma
precisely when all of them vanish. We have the following
\begin{corollary}[=Corollary \ref{cor-ddbar-real-analytic-open}]\label{cor-ddbar-real-analytic-open-0}
Let $\pi:(\mathcal X,X)\to(B,0)$ be a holomorphic deformation of a compact
complex manifold of dimension $n$, with $B$ a connected sufficiently small
polydisc. Each non-K\"ahlerness degree $\Delta^k(X_t)$ is upper semi-continuous
in the real analytic Zariski topology: for every integer $r$, the locus
$\{t\in B:\Delta^k(X_t)\geq r\}$ is real analytic. Consequently, there is a
dense real analytic Zariski open subset of $B$ on which all the degrees
$\Delta^k(X_t)$ are constant and minimal.
\end{corollary}
Question~\ref{question-jump-loci}(\ref{item-ddbar-open}) nevertheless has a negative
answer in general in its original complex analytic form. Indeed, there is a
holomorphic family of compact complex threefolds over a disc, with constant Hodge
numbers and Fr\"olicher degeneration at $E_1$, for which the ordinary $\p\pb$-lemma failure locus is a nonempty finite union
of smooth real analytic arcs through the origin.
This locus is not a complex analytic subset of the disc, since a proper complex
analytic subset of a disc is discrete. The construction uses flat torus bundles
over a genus-two curve; its details and proof will appear elsewhere.

For a global proper holomorphic submersion $\pi:\mathcal X\to B$, Theorem
\ref{thm-real-analytic-BC-jump-locus-0} remains valid over any complex
manifold $B$, and Corollary \ref{cor-ddbar-real-analytic-open-0} over any
connected complex manifold $B$: the real analytic assertions localize to
polydisc charts, while connectedness yields the density statements.
Combined with the numerical criterion of Angella--Tomassini, Corollary
\ref{cor-ddbar-real-analytic-open-0} also identifies the complement of the
$\p\pb$-lemma locus with the closed real analytic set
\[
S_{\p\pb}(\pi)
=\Bigl\{t\in B:\sum_{p,q=0}^{n}h^{p,q}_{BC}(X_t)
\geq 1+\sum_{k=0}^{2n}b_k(X)\Bigr\},
\]
and hence recovers \cite[Theorem~(6.5)]{Bin83} from the Bott--Chern--Aeppli
numerical viewpoint.

The semi-continuity of
the non-K\"ahlerness degrees $\Delta^k(X_t)$, which are sums of Bott--Chern
numbers much as the alternative jump loci $\chi^q_m(X)$ are aggregated
versions of the $\Sigma^i_m(X)$, is a real analytic counterpart of the
corresponding algebraic statements in generic vanishing theory
\cite{GL87,BW15b}.

In Section \ref{sec-iwasawa}, we test these results on the Kuranishi family of
the Iwasawa manifold, the classical example on which the Bott--Chern numbers
jump \cite{Nak75,Ang13}. By explicitly computing the transported operators for the
deformed Bott--Chern complex, we determine all of its nontrivial Bott--Chern
jump loci:
\begin{theorem}[=Theorem \ref{thm-iwasawa-jump-loci}]\label{thm-iwasawa-jump-loci-0}
For the Kuranishi family of the Iwasawa manifold, the only nontrivial
Bott--Chern cohomology jump loci are those in degrees $(2,2)$ and
$(2,0)=(0,2)$; they are cut out by explicit equations involving both $t$ and
$\bar t$, for instance
\[
J^{2,0}_{\mathrm{BC},2}(\pi)=\{D=0\},\qquad
J^{2,2}_{\mathrm{BC},7}(\pi)=\{L_1=L_3=L_4=L_5=0\},
\]
where $D=t_{11}t_{22}-t_{12}t_{21}$ and the $L_i$ are certain real analytic
functions in $(t,\bar t)$.
\end{theorem}
Note that $J^{2,0}_{\mathrm{BC},2}(\pi)=\{D=0\}$ is a complex analytic
hypersurface, while the loci in degree $(2,2)$ are in general only real
analytic; compare the remark after Theorem \ref{thm-real-analytic-BC-jump-locus}.
In particular, the real analyticity in Theorem
\ref{thm-real-analytic-BC-jump-locus-0} cannot be improved to complex
analyticity in general. For certain classes of manifolds, such as the
invariant complex structures on $6$-dimensional nilmanifolds, the behaviour
of the $\p\pb$-lemma under deformation has been studied explicitly
\cite{COUV16,AK17b}.

This work leaves several natural questions unanswered. First, Theorem
\ref{thm-iwasawa-jump-loci-0} shows that Question
\ref{question-jump-loci}(\ref{item-RZ}) in its original complex analytic form
has in general a negative answer: the Iwasawa example shows that
$J^{p,q}_{\mathrm{BC},l}(\pi)$ need not be a complex analytic subset of $B$
as soon as $q\neq 0$. It would be interesting to find sufficient conditions
on the families, or on the bidegrees $(p,q)$, ensuring that
$J^{p,q}_{\mathrm{BC},l}(\pi)$ is complex analytic. Second, Popovici--Stelzig--Ugarte have
introduced the higher-page Bott--Chern and Aeppli cohomologies in \cite{PSU21};
it would be interesting to know whether the corresponding jump loci are again
real analytic and whether jumping formulas of the type \eqref{eq-BCjump} hold
for them.

This paper is organized as follows. In Section 2 we recall the preliminary
material: the Hodge theory for Bott--Chern and Aeppli cohomology, the
Beltrami differentials describing deformations of complex structures in local
coordinates, and the extension operator $\rho_t$ together with the transported
differentials it defines. In Section 3 we develop the theory of real analytic
Bott--Chern/Aeppli deformations of $(p,q)$-forms. In Section 4 we establish the
jumping formulas and prove the main results, Theorem
\ref{thm-real-analytic-BC-jump-locus} and Corollary
\ref{cor-ddbar-real-analytic-open}. In Section \ref{sec-iwasawa} we carry out
the explicit computation of the Bott--Chern jump loci for the Kuranishi family
of the Iwasawa manifold.

\vskip 1\baselineskip \textbf{Statements and Declarations.}
The author has no competing interests to declare that are relevant to the content of
this article.

\vskip 1\baselineskip \textbf{Acknowledgements.} We would like to thank Xuanming Ye and Sheng Rao for useful discussions.

\vskip 1\baselineskip \textbf{AI Use Disclosure.} Generative AI was used for language polishing, typo checking, organizing the presentation of proofs, verifying specific computations and arguments, and occasionally suggesting alternative arguments or proof strategies during the search for proofs. The mathematical ideas and results presented in this paper are due to the author, who carefully verified every proof and takes full responsibility for its content.

\section{Preliminaries}
Let $\pi:(\mathcal X,X)\to(B,0)$ be a holomorphic deformation of a compact complex
manifold $X=X_0$ (i.e. a complex analytic family in the sense of Kodaira-Spencer
theory) of complex dimension $n$. We work on a sufficiently small polydisc $B$ and
shrink it when necessary.
\subsection{Harmonic theory}\label{subsec-harmonic-theory}
Fix a Hermitian metric on $X$, and write $A^{p,q}(X)$ for the
smooth $(p,q)$-forms; unless otherwise stated, adjoints and orthogonal
complements are taken with respect to the $L^2$ inner product induced by this
metric. The Bott--Chern and Aeppli Laplacians are the fourth-order formally
self-adjoint operators
\begin{equation}\label{eq-Laplacians}
\begin{aligned}
\square_{BC}={}&(\p\pb)(\p\pb)^*+(\p\pb)^*(\p\pb)
 +(\pb^*\p)(\pb^*\p)^*+(\pb^*\p)^*(\pb^*\p)
 +\pb^*\pb+\p^*\p,\\
\square_A={}&(\p\pb)^*(\p\pb)+(\p\pb)(\p\pb)^*
 +(\pb\p^*)^*(\pb\p^*)+(\pb\p^*)(\pb\p^*)^*
 +\pb\pb^*+\p\p^*
\end{aligned}
\end{equation}
(cf. \cite{Sch07,Ang14,HX25}). Both $\square_{BC}$ and $\square_A$ are strongly
elliptic. Standard elliptic theory then yields, in each bidegree $(p,q)$, the
orthogonal direct sum decompositions
\begin{equation}\label{eq-Hodge-BC}
A^{p,q}(X)=\mathcal{H}^{p,q}_{BC}(X)\oplus\bigl(\im\p\pb\bigr)\cap A^{p,q}(X)
 \oplus\bigl(\im\p^*+\im\pb^*\bigr)\cap A^{p,q}(X),
\end{equation}
\begin{equation}\label{eq-Hodge-A}
A^{p,q}(X)=\mathcal{H}^{p,q}_{A}(X)\oplus\bigl(\im(\p\pb)^*\bigr)\cap A^{p,q}(X)
 \oplus\bigl(\im\p+\im\pb\bigr)\cap A^{p,q}(X),
\end{equation}
where
\begin{equation}\label{eq-harmonic-spaces}
\begin{aligned}
\mathcal{H}^{p,q}_{BC}(X):&=\ker\square_{BC}\cap A^{p,q}(X)
 =\ker d\cap\ker(\p\pb)^*\cap A^{p,q}(X),\\
\mathcal{H}^{p,q}_{A}(X):&=\ker\square_{A}\cap A^{p,q}(X)
 =\ker\p\pb\cap\ker d^*\cap A^{p,q}(X)
\end{aligned}
\end{equation}
are the spaces of Bott--Chern and Aeppli harmonic forms; they are
finite-dimensional. Restricting \eqref{eq-Hodge-BC} and \eqref{eq-Hodge-A} to
the kernels of the relevant operators, we obtain
\begin{equation}\label{eq-Hodge-kernels}
\begin{aligned}
\ker d\cap A^{p,q}(X)&=\mathcal{H}^{p,q}_{BC}(X)\oplus
 \bigl(\im\p\pb\bigr)\cap A^{p,q}(X),\\
\ker(\p\pb)^*\cap A^{p,q}(X)&=\mathcal{H}^{p,q}_{BC}(X)\oplus
 \bigl(\im\p^*+\im\pb^*\bigr)\cap A^{p,q}(X),\\
\ker\p\pb\cap A^{p,q}(X)&=\mathcal{H}^{p,q}_{A}(X)\oplus
 \bigl(\im\p+\im\pb\bigr)\cap A^{p,q}(X),\\
\ker d^*\cap A^{p,q}(X)&=\mathcal{H}^{p,q}_{A}(X)\oplus
 \bigl(\im(\p\pb)^*\bigr)\cap A^{p,q}(X).
\end{aligned}
\end{equation}
In particular, integration of harmonic representatives gives canonical
isomorphisms
\[
H^{p,q}_{BC}(X)\cong\mathcal{H}^{p,q}_{BC}(X),\qquad
H^{p,q}_{A}(X)\cong\mathcal{H}^{p,q}_{A}(X),
\]
and the Hodge star operator induces isomorphisms
\[
*:\mathcal{H}^{p,q}_{BC}(X)\cong\mathcal{H}^{n-q,n-p}_{A}(X).
\]

We denote by
\[
\mathcal H_{BC}:A^{p,q}(X)\to\mathcal{H}^{p,q}_{BC}(X),\qquad
\mathcal H_A:A^{p,q}(X)\to\mathcal{H}^{p,q}_{A}(X)
\]
the orthogonal projections onto the harmonic spaces, and by $G_{BC}$ and $G_A$
the corresponding Green operators; by definition they satisfy
\begin{equation}\label{eq-green}
1=\mathcal H_{BC}+\square_{BC}G_{BC}=\mathcal H_{BC}+G_{BC}\square_{BC},
\qquad
1=\mathcal H_A+\square_A G_A=\mathcal H_A+G_A\square_A.
\end{equation}
Equivalently, $\square_{BC}G_{BC}=G_{BC}\square_{BC}=1-\mathcal H_{BC}$ on
$A^{p,q}(X)$, i.e. $G_{BC}$ inverts $\square_{BC}$ on
$(\mathcal{H}^{p,q}_{BC}(X))^\perp=(\im\p\pb)\oplus(\im\p^*+\im\pb^*)$, and
similarly with $BC$ replaced by $A$.
\begin{remark}\label{rk-green-commute}
It follows from \eqref{eq-Hodge-BC} and \eqref{eq-Hodge-A} that the Green operators commute with
the differentials in the sense that
\begin{equation}\label{eq-green-commute}
\p\pb G_A=G_{BC}\p\pb,\qquad (\p\pb)^*G_{BC}=G_A(\p\pb)^*.
\end{equation}
These identities will be used repeatedly in Sections 3 and 4.
\end{remark}

\subsection{Beltrami differentials in local coordinates}
Choose a transversely holomorphic trivialization (cf. \cite{Voi02I,Cle05,Ma05}) of the
family $\pi$, identifying the underlying differentiable manifolds of the fibers with
$X$. Let $\phi(t)\in A^{0,1}(X,T_X^{1,0})$ be the Beltrami differential which represent
the complex structure of $X_t:=\pi^{-1}(t)$ under this trivialization, with
$\phi(0)=0$.

By definition (cf. \cite{Kod86,MK71}), the Beltrami differential can be locally given
by
\[
\phi(t)=\left(\frac{\p w}{\p z}\right)^{-1}_{\alpha i}
\frac{\p w^{i}}{\p \bar{z}^{\beta}} d\bar{z}^{\beta}\otimes\frac{\p}{\p z^{\alpha}}
\]
and conversely,
\[
\psi=\left(\frac{\p z}{\p w}\right)^{-1}_{j\alpha }
\frac{\p z^{\alpha}}{\p \bar{w}^{i}} d\bar{w}^{i}\otimes\frac{\p}{\p w^{j}}\in
A^{0,1}(X_t, T^{1,0}_{X_t})
\]
is the Beltrami differential of $X$ w.r.t. $X_t$. We have
\[
dw^j=\frac{\p w^{j}}{\p z^{\alpha}}(1+i_{\phi}) dz^{\alpha}\quad\text{and}\quad
dz^{\alpha}=\frac{\p z^{\alpha}}{\p w^{j} }( 1+i_{\psi})dw^{j},
\]
and
\begin{equation}\label{eq-inverse-beltrami-coordinate}
\bar{\psi} = \left(\frac{\p \bar{z}}{\p \bar{w}}\right)^{-1}_{j\alpha} \frac{\p
\bar{z}^{\alpha}}{\p w^{i}} dw^{i} \otimes \frac{\p}{\p \bar{w}^{j}},
\quad e^{-i_{\bar{\psi}}}(d\bar{z}^{\alpha}) = \frac{\p \bar{z}^{\alpha}}{\p
\bar{w}^{j}} d\bar{w}^{j}
\end{equation}
Unlike $\phi(t)$, the dependence of converse Beltrami differential $\psi$ on $t$ is not
holomorphic. Nevertheless, we have the following:
\begin{proposition}
$\psi$ depends  real analytically on $t$.
\end{proposition}
\begin{proof}
Regard $dz,d\bar z,dw,d\bar w$ as column vectors, and set
$A=\p w/\p z$, $B=\p w/\p\bar z$, $C=\p z/\p w$, and
$D=\p z/\p\bar w$. Then $dw=A\,dz+B\,d\bar z$ and
$dz=C\,dw+D\,d\bar w$. Comparing these with the defining equations
$dw=A(dz+\phi\,d\bar z)$ and $dz=C(dw+\psi\,d\bar w)$ shows that
$\phi=A^{-1}B$ and $\psi=C^{-1}D$, where $\phi$ and $\psi$ denote their
coefficient matrices. The two Jacobian matrices are inverse to each other:
\[
\begin{pmatrix}C&D\\ \bar D&\bar C\end{pmatrix}
\begin{pmatrix}A&B\\ \bar B&\bar A\end{pmatrix}=I,
\qquad CA+D\bar B=I,\quad CB+D\bar A=0.
\]
The second block equation gives $D=-CB\bar A^{-1}$; substituting it into
the first gives $C(A-B\bar A^{-1}\bar B)=I$. Since $B=A\phi$ and
$\bar B=\bar A\bar\phi$, we obtain (cf.\ \cite[Lemma~2.4]{RZ18})
\[
\begin{aligned}
C&=(I-\phi\bar\phi)^{-1}A^{-1},&
D&=-(I-\phi\bar\phi)^{-1}\phi\bar A^{-1},\\
\psi&=C^{-1}D=-A\phi\bar A^{-1}.
\end{aligned}
\]
Under the transversely holomorphic
trivialization, $A$ and $\phi$ are holomorphic in $t$, so $\psi$ is real
analytic in $t$.
\end{proof}
\subsection{The extension operator $\rho_t$}
Following \cite[Sec.\,2.1]{Xia22}, define the extension operator $\rho_t$ on functions
and local one-forms by
\begin{equation}\label{eq-rho-local-definition}
\rho_t f=f,\qquad
\rho_t(dz^\alpha)=e^{i_{\phi(t)}}dz^\alpha
=\left(\frac{\p w}{\p z}\right)^{-1}_{\alpha i}dw^i,\qquad
\rho_t(d\bar z^\alpha)=\frac{\p\bar z^\alpha}{\p\bar w^i}\,d\bar w^i,
\end{equation}
Extending it to general differential forms by $\mathbb C$-linearity and compatibility
with the wedge product, these define a global operator
\[
\rho_t:A^{p,q}(X)\longrightarrow A^{p,q}(X_t),\qquad \text{with}~\rho_0=\mathrm{id}.
\]
\begin{lemma}\label{lem-rho-coordinate}
The following holds:
\[
\rho_t=e^{-i_{\bar\psi}}e^{i_{\phi(t)}}.
\]
\end{lemma}
\begin{proof} It is enough to show that they coincide on $1$-forms because
both $\rho_t$ and $e^{-i_{\bar\psi}}e^{i_{\phi(t)}}$ are $A^0(X)$-linear and compatible
with wedge products. In fact, $i_{\bar\psi}dw^i=0$, and the coordinate formula for
$e^{i_{\phi(t)}}dz^\alpha$ gives
\[
e^{-i_{\bar\psi}}e^{i_{\phi(t)}}dz^\alpha=(\p w/\p z)^{-1}_{\alpha
i}dw^i=\rho_t(dz^\alpha).
\]
Similarly, it also agrees on $d\bar z^\alpha$, because $i_{\phi(t)}d\bar z^\alpha=0$
and \eqref{eq-inverse-beltrami-coordinate} gives $e^{-i_{\bar\psi}}d\bar
z^\alpha=(\p\bar z^\alpha/\p\bar w^i)d\bar w^i$. Thus the operators agree on all forms.
\end{proof}
\noindent\textbf{Remark.} Rao--Zhao's extension operator $e^{i_{\phi(t)}\mid
i_{\overline{\phi(t)}}}$ applies $e^{i_{\overline{\phi(t)}}}$ to the $(0,q)$-factor
\cite[Sec.\,~2.1]{RZ18}, while $\rho_t$ uses the $(0,q)$-projection specified above.
The two operators agree on $(p,0)$-forms but generally differ on $(p,q)$-forms with
$q>0$. The former commutes with complex conjugation \cite[Lemma~2.10]{RZ18}; $\rho_t$
generally does not.
\subsection{The transported differential $d_{\rho_t}$}
First, if locally $\phi(t)=\phi^\alpha_{\bar\beta}(t)d\bar z^\beta\otimes\frac{\p}{\p
z^\alpha}$ and $u$ is a differential form on $X$, define the contraction operator
\[
i_{\phi(t)}u:=\phi^\alpha_{\bar\beta}(t)d\bar z^\beta\wedge\left(\frac{\p}{\p
z^\alpha}\lrcorner u\right),
\]
and
\begin{equation}\label{eq-deformed-differential-def}
\begin{aligned}
\mathcal L_{\phi(t)}^{1,0}&:=[i_{\phi(t)},\p],\qquad
\pb_{\phi(t)}:=\pb-\mathcal L_{\phi(t)}^{1,0},\\
d_{\phi(t)}&:=d-\mathcal L_{\phi(t)}^{1,0}=\p+\pb_{\phi(t)}.
\end{aligned}
\end{equation}
The contraction $i_{\bar\psi}$ is defined analogously. Now set
\begin{equation}\label{eq-transported-differential-def}
d_{\rho_t}:=\rho_t^{-1}d\rho_t,\qquad
\theta_t:=e^{-i_{\phi(t)}}[i_{\bar\psi},\pb_t]e^{i_{\phi(t)}}.
\end{equation}
We make the following observation:
\begin{lemma}\label{lem-transported-differential}
The transported differential and its components satisfy
\[
d_{\rho_t}=d_{\phi(t)}+\theta_t=(\p+\theta_t)+\pb_{\phi(t)},\qquad
\rho_t^{-1}\p_t\rho_t=\p+\theta_t,\qquad
\rho_t^{-1}\pb_t\rho_t=\pb_{\phi(t)}.
\]
Consequently, $\rho_t$ identifies the double complex on $X$ with the ordinary double
complex on $X_t$:
\[
\left(
\p+\theta_t,
\bar\p_{\phi(t)};
A^{\bullet,\bullet}(X)
\right)
\cong
\left(
\p_t,\bar\p_t;
A^{\bullet,\bullet}(X_t)
\right).
\]
\end{lemma}
\begin{proof}

Note that for a $(p,q)$-form on $X$ which is locally of the form $\xi\wedge\eta$ where
$\xi,\eta$ are respectively $(p,0), (0,q)$-form, then
  \[
  e^{-i_{\bar{\psi}}}e^{i_{\phi(t)}}(\xi\wedge\eta)=e^{-i_{\bar{\psi}}}(e^{i_{\phi(t)}}\xi\wedge\eta)=e^{i_{\phi(t)}}\xi\wedge
  e^{-i_{\bar{\psi}}}\eta\in A^{p,q}(X_t),
  \]
because $e^{i_{\phi(t)}}\xi\in A^{p,0}(X_t)$ and $e^{i_{\bar{\psi}}}:A^{0,q}(X_t)\to
A^{0,q}(X)$ has inverse $e^{-i_{\bar{\psi}}}$.
\begin{align*}
\rho^{-1} d \rho=e^{-i_{\phi(t)}}e^{i_{\bar{\psi}}} d
e^{-i_{\bar{\psi}}}e^{i_{\phi(t)}}=& e^{-i_{\phi(t)}}(
d+[i_{\bar{\psi}},\pb_t])e^{i_{\phi(t)}}\\
=& d-\mathcal{L}_{\phi(t)}^{1,0}+e^{-i_{\phi(t)}}[i_{\bar{\psi}},\pb_t]e^{i_{\phi(t)}}
\end{align*}
By \cite[Theorem~2.6]{Xia22}, $e^{-i_{\phi(t)}}e^{i_{\bar{\psi}}} \pb_t
e^{-i_{\bar{\psi}}}e^{i_{\phi(t)}}=\rho^{-1}\pb_t\rho=\pb_{\phi(t)}$, so we have
\begin{align*}
e^{-i_{\phi(t)}}e^{i_{\bar{\psi}}} \p_t
e^{-i_{\bar{\psi}}}e^{i_{\phi(t)}}&=\p+e^{-i_{\phi(t)}}[i_{\bar{\psi}},\pb_t]e^{i_{\phi(t)}}\\
&=\p+e^{-i_{\phi(t)}}\mathcal{L}_{\bar{\psi}}^{1,0}(X_t)e^{i_{\phi(t)}}
\end{align*}
\end{proof}

It seems that the double complex $\left(\p+\theta_t,\bar\p_{\phi(t)};A^{\bullet,\bullet}(X)\right)$ is less rigid than the deformed one $\left(\p,\bar\p_{\phi(t)};A^{\bullet,\bullet}(X)\right)$ (see also \cite{HX26,Fla20}):
\begin{example}[Failure of the $\p\pb_{\phi(t)}$-lemma while $\p_t\pb_t$-lemma holds]
The implication from the $\p_t\pb_t$-lemma on $X_t$ to the
$\p\pb_{\phi(t)}$-lemma on $X$ is false. Let $X$ be the holomorphically
parallelizable Nakamura manifold and take the one-parameter deformation
\[
\phi(t)=t\,d\bar z^1\otimes\frac{\p}{\p z^1}
\]
of \cite[Example~6.2]{Xia19dBC}. For every sufficiently small $t\ne0$,
$X_t$ satisfies the $\p_t\pb_t$-lemma \cite[Proposition~4.2(i)]{AK17b}, so
Lemma~\ref{lem-transported-differential} shows that the transported double
complex $(A^{\bullet,\bullet}(X),\p+\theta_t,\pb_{\phi(t)})$ satisfies the
$(\p+\theta_t)\pb_{\phi(t)}$-lemma. On the other hand, the Dolbeault
dimensions in \cite[Table~10]{AK17b} give
\[
\dim H_{\p}^{1,1}(X)=\dim H_{\pb}^{1,1}(X)=7,
\qquad
\dim H_{\pb_{\phi(t)}}^{1,1}(X)
=\dim H_{\pb_t}^{1,1}(X_t)=3.
\]
Here the first equality follows by complex conjugation, and the last
equality follows from Lemma~\ref{lem-transported-differential}. If the
$\p\pb_{\phi(t)}$-lemma held, the natural maps from its Bott--Chern
cohomology to both $H_{\p}^{1,1}(X)$ and
$H_{\pb_{\phi(t)}}^{1,1}(X)$ would be isomorphisms
\cite[Proposition~5.2]{Xia19dBC}, contradicting these
dimensions. Thus $X$ does not satisfy the $\p\pb_{\phi(t)}$-lemma.
\end{example}
\section{Real analytic deformations of $(p,q)$-forms}
\subsection{Real analytic Bott--Chern and Aeppli deformations of $(p,q)$-forms}
By Lemma~\ref{lem-transported-differential}, $\p+\theta_t$ and $\pb_{\phi(t)}$ are the
pullbacks of $\p_t$ and $\pb_t$ under $\rho_t$, respectively.

\begin{definition}\label{def-real-analytic-BC-A-deformation}
Let $T\subseteq B$ be a real analytic subset containing $0$. Given a $(p,q)$-form
$y\in\ker d$ in the Bott--Chern case or $y\in\ker\p\pb$ in the Aeppli case, a
\emph{real analytic Bott--Chern/Aeppli deformation} of $y$ on $T$ is a family of
$(p,q)$-forms $\sigma(t)$ such that
\begin{itemize}
\item[1.] $\sigma(t)$ is real analytic in $t\in T$ and $\sigma(0)=y$;
\item[2.] for every $t\in T$, the following holds respectively:
  \begin{itemize}
  \item $(\p+\theta_t)\sigma(t)=\pb_{\phi(t)}\sigma(t)=0$ (Bott--Chern);
  \item $(\p+\theta_t)\pb_{\phi(t)}\sigma(t)=0$ (Aeppli).
  \end{itemize}
\end{itemize}
Here real analyticity on $T$ means local real analytic dependence on $t$ and $\bar t$.

For $\alpha\in H_{BC}^{p,q}(X)$ or $\alpha\in H_A^{p,q}(X)$, a real analytic
deformation of $\alpha$ on $T$ is a triple $(y,\sigma(t),T)$ with $y\in\alpha$ and
$\sigma(t)$ a Bott--Chern/Aeppli deformation of $y$. Two such deformations
$(y,\sigma(t),T)$ and $(y',\sigma'(t),T)$ of $\alpha$ are \emph{equivalent} if, for
every $t\in T$,
\[
[\rho_t\sigma(t)]=[\rho_t\sigma'(t)]\quad\text{in }H_{BC}^{p,q}(X_t)
\quad\text{or, respectively, in }H_A^{p,q}(X_t).
\]
\end{definition}

\begin{definition}\label{def-canonical-real-analytic-BC-A-deformation}
With respect to the fixed Hermitian metric on $X$, a real analytic Bott--Chern/Aeppli
deformation $\sigma(t)$ of $y$ on $T$ is called \emph{canonical} in the respective
cases below:
\begin{description}
\item[Bott--Chern] For $y\in\ker d$, the deformation has the form
\[
\sigma(t)=\sigma^h(t)+(\p+\theta_t)\pb_{\phi(t)}u,
\]
where $u\in A^{p-1,q-1}(X)$ is independent of $t$ and
\[
\sigma^h(t)=\mathcal H_{BC}y+G_{BC}A_t\sigma^h(t),\qquad
\p\pb u=y-\mathcal H_{BC}y.
\]
Here $A_t$ is the operator in Proposition~\ref{prop-unique small solution}.
\item[Aeppli] For $y\in\ker\p\pb$, the deformation has the form
\[
\sigma(t)=\sigma^h(t)+(\p+\theta_t)v+\pb_{\phi(t)}u,
\]
where $v\in A^{p-1,q}(X)$ and $u\in A^{p,q-1}(X)$ are independent of $t$ and
\[
\begin{aligned}
\sigma^h(t)&=\mathcal H_Ay-G_A(\p\pb)^*
  (\theta_t\pb_{\phi(t)}-\p i_{\phi(t)}\p)\sigma^h(t),\\
\p v+\pb u&=y-\mathcal H_Ay.
\end{aligned}
\]
\end{description}
\end{definition}

In particular, if $y=\p\pb u$, then $(\p+\theta_t)\pb_{\phi(t)}u$ is a canonical real
analytic Bott--Chern deformation of $y$. If $y=\p v+\pb u$, then
$(\p+\theta_t)v+\pb_{\phi(t)}u$ is a canonical real analytic Aeppli deformation of $y$.

We have the following observation:
\begin{proposition}\label{prop-unique small solution}
Let $\pi: (\mathcal{X}, X)\to (B,0)$ be a complex analytic family such that for each
$t\in B$ the complex structure on $X_t$ is represented by Beltrami differential
$\phi(t)$. Assume $X$ is equipped with a fixed Hermitian metric.
\begin{enumerate}
  \item For any $\sigma \in A^{p,q}(X)$, if for some fixed $t\in B$ there holds:
      $(d_{\phi(t)}+\theta_t) \sigma=0$, or equivalently
      \[
      (\p+\theta_t)\sigma=(\pb - \mathcal{L}_{\phi(t)}^{1,0}) \sigma =0,
      \]
      and $(\p\pb)^*\sigma=0$, then we must have
\[
\sigma = \mathcal{H}_{BC}\sigma + G_{BC}A_t\sigma,
\]
where $\mathcal{H}_{BC}: A^{p,q}(X)\to \mathcal{H}^{p,q}_{BC}(X)$ is the projection
operator to harmonic space and $A_t= \big((\p\pb)^*\p+ (\pb^*\p)\p^*+ \pb^*
\big)\mathcal{L}_{\phi(t)}^{1,0}- \big( (\pb^*\p)^*\pb^*+ \p^* \big)\theta_t$.
  \item For any fixed $\sigma_0\in \mathcal{H}^{p,q}_{BC}(X)$ and sufficiently
      small $t\in B$, the equation
\begin{equation}\label{eq:kuranishi}
\sigma=\sigma_0 + G_{BC}A_t\sigma,
\end{equation}
has a unique solution.
\item The solution of \eqref{eq:kuranishi} depends real analytically on $t$;
\item $\ker(d_{\phi(t)}+\theta_t)\cap\im(\p\bar{\p})^*
    =(\im\p+\im\pb)\cap\im\big((\p+\theta_t)\pb_{\phi(t)}\big)^*=0$ for small $t$.
\end{enumerate}
\end{proposition}

\begin{proof}
Fix a finite coordinate cover of $X$, together with relatively compact
subcharts still covering $X$ and local frames for the form bundles; all
coefficient H\"older norms below are taken in these fixed subcharts.
$(1)$ This follows from the Hodge decomposition for $\square_{BC}$:
\begin{align*}
\sigma =& \mathcal{H}_{BC}\sigma + G_{BC}\square_{BC} \sigma\\
       =& \mathcal{H}_{BC}\sigma + G_{BC}\Big((\p\pb)^*(\p\pb)+
       (\pb^*\p)(\pb^*\p)^*+(\pb^*\p)^*(\pb^*\p)+ \pb^*\pb + \p^*\p\Big) \sigma\\
       =& \mathcal{H}_{BC}\sigma + G_{BC}\big((\p\pb)^*\p+ (\pb^*\p)\p^*+ \pb^*
       \big)\mathcal{L}_{\phi(t)}^{1,0}\sigma-G_{BC}\big( (\pb^*\p)^*\pb^*+ \p^*
       \big)\theta_t\sigma\\
       =& \mathcal{H}_{BC}\sigma + G_{BC}A_t\sigma.
\end{align*}

$(2)$ Fix $0<\alpha<1$ and choose $k$ sufficiently large. We write
$\|\tau\|_{k+\alpha}$ for the $C^{k,\alpha}$ H\"older norm of a form, while
$\|\phi(t)\|_{k+\alpha}$ and $\|\theta_t\|_{k+\alpha}$ denote the corresponding
norms of their coefficients in the fixed subcharts. On each bidegree, write
$\theta_t=\sum_j a_{j,t}\partial_{x_j}+b_t$; its norm is the maximum, over
the finitely many bidegrees, of the sums of the $C^{k,\alpha}$ norms of these
matrix-valued coefficients. This coefficient norm controls
$\theta_t:C^{k+1,\alpha}\to C^{k,\alpha}$, and different fixed finite covers
give equivalent norms.
Elliptic estimates for $G_{BC}$ show that $G_{BC}A_t$ is bounded on this H\"older
space. Since $\phi(0)=0$ and $\theta_0=0$, its operator norm tends to zero as $t\to0$.
After shrinking $B$, we therefore have
\begin{equation}\label{eq-BC-contraction}
\|G_{BC}A_t\tau\|_{k+\alpha}
\leq C\big(\|\phi(t)\|_{k+\alpha}+\|\theta_t\|_{k+\alpha}\big)
\|\tau\|_{k+\alpha}
\leq \frac12\|\tau\|_{k+\alpha}
\end{equation}
for all $t\in B$, where $C$ depends only on $k$ and $\alpha$. Hence the
Neumann series
\begin{equation}\label{eq-BC-Neumann}
\sigma_t=(1-G_{BC}A_t)^{-1}\sigma_0=\sum_{N\geq0}(G_{BC}A_t)^N\sigma_0
\end{equation}
converges in the $C^{k,\alpha}$-norm and gives a solution of \eqref{eq:kuranishi}.
If $\sigma$ and $\sigma'$ are two solutions and $\tau=\sigma-\sigma'$, then
$\tau=G_{BC}A_t\tau$, and \eqref{eq-BC-contraction} implies $\tau=0$. This proves
uniqueness. For smoothness, applying $\square_{BC}$ to \eqref{eq:kuranishi} and using
that the range of $A_t$ is orthogonal to $\mathcal H_{BC}^{p,q}(X)$, we obtain
\[
\square_{BC}\sigma=(1-\mathcal H_{BC})A_t\sigma=A_t\sigma.
\]
Thus
\begin{equation}\label{regularity eq}
\square_{BC}\sigma-A_t\sigma=0,
\end{equation}
which is an elliptic equation for small $t$, and elliptic regularity shows that
$\sigma$ is smooth.

$(3)$ The Neumann series in \eqref{eq-BC-Neumann} is a convergent series in the
Banach algebra of bounded operators on
$C^{k,\alpha}(X,\Lambda^{p,q}T^*X\otimes\C)$. Since $\phi(t)$ and the
coefficients of $\theta_t$ depend real analytically on $(t,\bar t)$, the map
\[
t\longmapsto G_{BC}A_t
\]
is real analytic with values in this Banach algebra, after shrinking $B$ if
necessary. Hence $(1-G_{BC}A_t)^{-1}$, and consequently $\sigma_t$, depends real
analytically on $t$ with values in $C^{k,\alpha}$. This holds for every
sufficiently large $k$. Together with the uniform elliptic regularity for
\eqref{regularity eq}, it shows that $\sigma_t$ is a real analytic family of
smooth forms; equivalently, it is real analytic with values in every
$C^{m,\alpha}$-space.

More explicitly, without loss of generality assume that $B$ is a small disc in
$\C$ and expand
\[
G_{BC}A_t=\sum_{i,j\geq0}G_{BC}A_{i\bar{j}}t^i\bar{t}^j,
\qquad A_{0\bar0}=0,
\]
with convergence in the bounded-operator norm. Equating coefficients in
\eqref{eq:kuranishi} gives
\[
\sigma_t=\sum_{k,l\geq0}\sigma_{kl}t^k\bar{t}^l,\qquad \sigma_{00}=\sigma_0,
\]
where
\[
\sigma_{kl}=G_{BC}\sum_{i=0}^{k}\sum_{j=0}^{l}
A_{i\bar j}\sigma_{k-i,l-j},\qquad (k,l)\neq(0,0).
\]
Each $\sigma_{kl}$ is smooth by elliptic regularity.

$(4)$ Assume
$\sigma\in\ker(d_{\phi(t)}+\theta_t)\cap\im(\p\bar{\p})^*$. Then
$\mathcal H_{BC}\sigma=0$, and $(1)$ gives
\[
\sigma=G_{BC}A_t\sigma.
\]
Thus $\sigma$ is the solution of \eqref{eq:kuranishi} with $\sigma_0=0$, and the
uniqueness in $(2)$ gives $\sigma=0$.

For the second vanishing, let
$u\in(\im\p+\im\pb)\cap\im\big((\p+\theta_t)\pb_{\phi(t)}\big)^*$.
Let $*$ be the Hodge star for the fixed Hermitian metric, and let
$\varepsilon$ act on forms of total
degree $k$ as multiplication by $(-1)^k$. On the complementary bidegrees, define
\[
\widetilde\p_t= *\circ\pb_{\phi(t)}^*\circ *^{-1}\circ\varepsilon,\qquad
\widetilde{\bar\p}_t= *\circ(\p+\theta_t)^*\circ *^{-1}\circ\varepsilon.
\]
The adjoint identity
$\pb_{\phi(t)}^*=-*\bigl(\p-[i_{\overline{\phi(t)}},\pb]\bigr)*$
(cf. \cite[Proposition~2.1]{HX25}), together with $*^2=\varepsilon$, gives
\[
\widetilde\p_t=\p+U_t,\qquad
U_t:=-[i_{\overline{\phi(t)}},\pb],\qquad
\widetilde{\bar\p}_t=\pb+V_t,\qquad
V_t:=*\theta_t^**^{-1}\varepsilon.
\]
Then $v=*u$ satisfies
\[
v\in(\im\p^*+\im\pb^*)\cap
\im(\widetilde\p_t\widetilde{\bar\p}_t)
\subseteq\ker(\p\pb)^*\cap
\ker(\widetilde\p_t+\widetilde{\bar\p}_t),
\qquad \mathcal H_{BC}v=0.
\]
Since
$\p v=-U_tv$ and $\pb v=-V_tv$, the Bott--Chern Hodge decomposition, exactly
as in $(1)$, gives
\[
v=G_{BC}\widetilde A_t v,
\]
where
\[
\widetilde A_t=
-\bigl((\p\pb)^*\p+(\pb^*\p)\p^*+\pb^*\bigr)V_t
-\bigl((\pb^*\p)^*\pb^*+\p^*\bigr)U_t.
\]
The operator norm of $G_{BC}\widetilde A_t$ on the H\"older space used in $(2)$
tends to zero with $t$. Thus $v=G_{BC}\widetilde A_t v$ is the fixed-point
equation with zero harmonic term, whose unique solution is $v=0$. Consequently
$u=0$.
\end{proof}
Note that the solution $\sigma$ of \eqref{eq:kuranishi} automatically satisfies
$(\p\pb)^*\sigma=0$ in view of
\[
(\p\pb)^*G_{BC}=G_{A}(\p\pb)^*.
\]

\begin{lemma}\label{lem-ddbar*-closed-rep of deformed-BC-coho}
The natural map
\begin{equation}\label{eq-natural map}
\frac{\ker(\p\pb)^*\cap\ker (d_{\phi(t)}+\theta_t) \cap
A^{p,q}(X)}{\ker(\p\pb)^*\cap\im(\p+\theta_t)\pb_{\phi(t)} \cap
A^{p,q}(X)}\longrightarrow \frac{\ker (d_{\phi(t)}+\theta_t) \cap
A^{p,q}(X)}{\im(\p+\theta_t)\pb_{\phi(t)} \cap A^{p,q}(X)}
\end{equation}
is an isomorphism.
\end{lemma}

\begin{proof}The map is well defined and injective by the definition of the
quotient on the left. We prove surjectivity by constructing a representative in
the fixed gauge $\ker(\p\pb)^*$.

Put
\begin{equation}\label{eq-BC-gauge-perturbation}
R_t:=\theta_t\pb_{\phi(t)}-\p i_{\phi(t)}\p,
\qquad
(\p+\theta_t)\pb_{\phi(t)}=\p\pb+R_t.
\end{equation}
Fix $\sigma\in A^{p,q}(X)$ with $(d_{\phi(t)}+\theta_t)\sigma=0$. Fix also
$0<\alpha<1$ and a sufficiently large integer $k$, and write
\[
\mathcal E^{k,\alpha}:=C^{k,\alpha}
(X,\Lambda^{p-1,q-1}T^*X\otimes\C)
\]
in this proof. Following the Hodge-theoretic fixed-point method of Liu--Zhu
\cite{LZ20}, define $\mathcal T_t:\mathcal E^{k,\alpha}\to\mathcal E^{k,\alpha}$ by
\[
\mathcal T_t(u):=G_A(\p\pb)^*\sigma-G_A(\p\pb)^*R_tu.
\]
Elliptic estimates for $G_A$, together with $R_0=0$, give
\begin{equation}\label{eq-BC-gauge-contraction}
\|G_A(\p\pb)^*R_tu\|_{k+\alpha}
\leq C\big(\|\phi(t)\|_{k+\alpha}+\|\theta_t\|_{k+\alpha}\big)
\|u\|_{k+\alpha}
\leq\frac12\|u\|_{k+\alpha}
\end{equation}
for all $u\in\mathcal E^{k,\alpha}$, after shrinking $B$ if necessary; this is
the same estimate as in \eqref{eq-A-contraction}. Consequently,
\[
\|\mathcal T_t(u)-\mathcal T_t(v)\|_{k+\alpha}
=\|G_A(\p\pb)^*R_t(u-v)\|_{k+\alpha}
\leq\frac12\|u-v\|_{k+\alpha}
\]
for all $u,v\in\mathcal E^{k,\alpha}$. Thus $\mathcal T_t$ is a contraction on
the Banach space $\mathcal E^{k,\alpha}$. The Banach fixed point theorem gives a
unique $u\in\mathcal E^{k,\alpha}$ satisfying
\begin{equation}\label{eq-BC-gauge-fixed-point}
u=\mathcal T_t(u)=G_A(\p\pb)^*\sigma-G_A(\p\pb)^*R_tu.
\end{equation}
Equivalently, the solution is given by the convergent Neumann series
\[
u=\sum_{N=0}^{\infty}\bigl(-G_A(\p\pb)^*R_t\bigr)^N
G_A(\p\pb)^*\sigma
\]
in $\mathcal E^{k,\alpha}$.
As $u\in\im(\p\pb)^*$, the Aeppli Hodge decomposition gives
$\square_Au=(\p\pb)^*\p\pb u$. Applying $\square_A$ to
\eqref{eq-BC-gauge-fixed-point} and using that $\im(\p\pb)^*$ is orthogonal to
$\mathcal H_A^{p-1,q-1}(X)$, we obtain
\[
\square_Au+(\p\pb)^*R_tu=(\p\pb)^*\sigma.
\]
This is an elliptic equation for small $t$, so $u$ is smooth, and moreover
\[
(\p\pb)^*(\p+\theta_t)\pb_{\phi(t)}u
=(\p\pb)^*(\p\pb+R_t)u=(\p\pb)^*\sigma.
\]
Therefore
\[
\widetilde\sigma:=\sigma-(\p+\theta_t)\pb_{\phi(t)}u
\]
is smooth, belongs to $\ker(\p\pb)^*$, and satisfies
$(d_{\phi(t)}+\theta_t)\widetilde\sigma=0$ because
$(d_{\phi(t)}+\theta_t)(\p+\theta_t)\pb_{\phi(t)}=0$. Thus
$\widetilde\sigma$ represents the same Bott--Chern class as $\sigma$, proving
surjectivity.
\end{proof}
Alternatively, one can prove the lemma by combining the undeformed
and deformed Bott--Chern Hodge decompositions, following the arguments of Xia and
Hu--Xia \cite{Xia19dBC,HX25}; the fixed-point argument above instead makes the
gauge correction explicit.
\begin{remark}\label{rk-BC-deformation-obstruction}
For a $d$-closed $(p,q)$-form $y$, the first-order Bott--Chern deformation
equations are
\[
\p\sigma_1=\pb i_{\bar\psi_1}y,\qquad
\pb\sigma_1=-\p i_{\phi_1}y,
\]
where $\phi_1$ and $\bar\psi_1$ are the degree-one parts of $\phi(t)$ and
$\bar\psi$, respectively. If the natural maps
$\iota^{p+1,q}_{BC,\pb}:H^{p+1,q}_{BC}(X)\to H^{p+1,q}_{\pb}(X)$ and
$\iota^{p,q+1}_{BC,\p}:H^{p,q+1}_{BC}(X)\to H^{p,q+1}_{\p}(X)$ are injective
(the two mild $\p\pb$-lemma assumptions of \cite[Section~3.1]{RWZ21}), then
the right-hand sides are $\p\pb$-exact and these equations are solvable.
Moreover, the change of unknown and the inductive estimates of
Rao--Wan--Zhao \cite[Sections~4.2--4.3]{RWZ19} show that every first-order
solution extends to a convergent real analytic Bott--Chern deformation.
For a Dolbeault-cohomological approach in the real analytic category to
higher-order Kodaira--Spencer maps and obstruction formulas in infinitesimal
deformations, see Lin--Ye \cite[Sections~2--4 and Remark~3.4]{LinYe23}.
\end{remark}

\subsection{The dimension of $\ker(\p\pb)^*\cap\im(\p+\theta_t)\pb_{\phi(t)}$}
We first record two consequences of deforming an Aeppli-exact form. The first
will be used in the dimension formula below, and the second in Section~4.
\begin{lemma}\label{lem-Aeppli-exact-projections}
Let $\pi:(\mathcal X,X)\to(B,0)$ be a complex analytic family, and fix a
Hermitian metric on $X$. Fix a bidegree $(p,q)$, and put
$W=(\im\p+\im\pb)\cap A^{p,q}(X)$. For $w\in W$, define
\[
v_w:=\bigl(\pb(\p\pb)^*+\pb^*\pb\p^*+\p^*\bigr)G_Aw,
\qquad
u_w:=\bigl(\p^*\p\pb^*+\pb^*\bigr)G_Aw,
\]
and set $w_t=(\p+\theta_t)v_w+\pb_{\phi(t)}u_w$ and
$x_0(w)=w_t-(\p\pb)^*\p\pb G_Aw_t$. For sufficiently small $t$:
\begin{enumerate}
\item $w_t\in\ker((\p+\theta_t)\pb_{\phi(t)})$,
$x_0(w)\in\ker\p\pb$, and
\[
\ker\p\pb\cap A^{p,q}(X)
=\mathcal H_A^{p,q}(X)+\{x_0(w):w\in W\}.
\]
Moreover, $w_t$ satisfies the fixed-point equation
\begin{equation}\label{eq-Aeppli-exact-fixed-point}
w_t=x_0(w)-(\p\pb)^*G_{BC}
(\theta_t\pb_{\phi(t)}-\p i_{\phi(t)}\p)w_t.
\end{equation}
\item Every $\sigma\in\ker((\p+\theta_t)\pb_{\phi(t)})\cap A^{p,q}(X)$
admits $w\in W$ such that
$\sigma-w_t\in\ker d^*\cap\ker((\p+\theta_t)\pb_{\phi(t)})$.
\end{enumerate}
\end{lemma}
\begin{proof}
Since $\mathcal H_Aw=0$ and $\p\pb w=0$,
\eqref{eq-Laplacians} and \eqref{eq-green-commute} give
$w=\p v_w+\pb u_w$. Since $\square_A$ is strongly elliptic of order four,
its Green operator satisfies the Schauder estimate
\[
\|G_Aw\|_{k+4+\alpha}\leq C_{k,\alpha}\|w\|_{k+\alpha}.
\]
The differential operators applied to $G_Aw$ in the formulas for
$v_w$ and $u_w$ have order at most three. Hence, for each sufficiently
large $k$ and $0<\alpha<1$,
\[
\|v_w\|_{k+1+\alpha}+\|u_w\|_{k+1+\alpha}
\leq C_{k,\alpha}\|w\|_{k+\alpha}.
\]
Consequently,
\[
\|w_t-w\|_{k+\alpha}
\leq C_{k,\alpha}
\bigl(\|\theta_t\|_{k+\alpha}
+\|\phi(t)\|_{k+1+\alpha}\bigr)\|w\|_{k+\alpha}.
\]
Here we used $w_t-w=\theta_t v_w-\mathcal L_{\phi(t)}^{1,0}u_w$.
The double-complex identities also give
$w_t\in\ker((\p+\theta_t)\pb_{\phi(t)})\cap
(\im(\p+\theta_t)+\im\pb_{\phi(t)})$.

Let $\operatorname{pr}_W$ be the orthogonal projection onto $W$. By
\eqref{eq-Laplacians}, \eqref{eq-Hodge-A}, and \eqref{eq-green},
\begin{equation}\label{eq-Aeppli-W-projection}
\operatorname{pr}_W=1-\mathcal H_A-(\p\pb)^*\p\pb G_A,
\qquad
\operatorname{pr}_Ww_t=(1-\mathcal H_A)x_0(w).
\end{equation}
The first identity and \eqref{eq-Hodge-kernels} show that
$x_0(w)\in\ker\p\pb$ and
$\ker\operatorname{pr}_W=\ker d^*$.
For $W^{k,\alpha}:=\overline W^{\,C^{k,\alpha}}$, define the bounded operator
\[
\Psi_t:W^{k,\alpha}\longrightarrow W^{k,\alpha},\qquad
\Psi_t(w):=\operatorname{pr}_Ww_t
=\operatorname{pr}_W\bigl((\p+\theta_t)v_w+\pb_{\phi(t)}u_w\bigr).
\]
The first identity in \eqref{eq-Aeppli-W-projection} makes
$\operatorname{pr}_W$ an order-zero
pseudodifferential operator, hence bounded on $C^{k,\alpha}$. The estimate
above gives
\[
\|\Psi_t-\mathrm{id}\|_{\mathcal L(W^{k,\alpha})}
\leq C_{k,\alpha}\bigl(\|\theta_t\|_{k+\alpha}
+\|\phi(t)\|_{k+1+\alpha}\bigr)\longrightarrow0.
\]
Thus $\Psi_t$ is invertible on $W^{k,\alpha}$ by a Neumann series for small $t$.

The formulas for $v_w,u_w$ extend to all $C^{k,\alpha}$ forms. On
$C^{k,\alpha}(X,\Lambda^{p,q}T^*X\otimes\C)$ define
\[
\widehat\Psi_t(x):=x+\operatorname{pr}_W\bigl(
\theta_t v_{\operatorname{pr}_W x}
-\mathcal L_{\phi(t)}^{1,0}u_{\operatorname{pr}_W x}\bigr).
\]
The identity $w_t-w=\theta_t v_w-\mathcal L_{\phi(t)}^{1,0}u_w$ shows
that $\widehat\Psi_t=\Psi_t$ on $W$, hence on $W^{k,\alpha}$ by
continuity. Since $G_A$ has order $-4$ and the other operators in the
correction term have combined order at most $4$, $\widehat\Psi_t$ has
order $0$. Its principal symbol tends to the identity as $t\to0$, because
$\theta_0=\phi(0)=0$; thus it is elliptic for small $t$.
For $y\in W$, the element $w=\Psi_t^{-1}y\in W^{k,\alpha}$ satisfies
$\widehat\Psi_t w=y$ and is smooth by elliptic regularity. Since
$\operatorname{pr}_Ww=w$ and $\operatorname{pr}_W$ maps smooth forms into
$W$, we get $w\in W$. Since $\Psi_t(W)\subseteq W$, it follows that
$\Psi_t:W\to W$ is an automorphism.

By \eqref{eq-Hodge-kernels},
$\ker\p\pb\cap A^{p,q}(X)=\mathcal H_A^{p,q}(X)\oplus W$.
The invertibility of $\Psi_t$ gives the equality in $(1)$. Also,
$\p\pb w_t=-(\theta_t\pb_{\phi(t)}-\p i_{\phi(t)}\p)w_t$;
using \eqref{eq-green-commute} in the definition of $x_0(w)$ gives
\eqref{eq-Aeppli-exact-fixed-point}. Finally, choose $w$ with
$\Psi_t(w)=\operatorname{pr}_W\sigma$.
Then $\sigma-w_t\in\ker\operatorname{pr}_W=\ker d^*$ and belongs to
$\ker((\p+\theta_t)\pb_{\phi(t)})$, proving $(2)$.
\end{proof}

We now apply the lemma to the dimension of the deformed exact subspace.
\begin{proposition}\label{prop-kerppb*-imagep+ppbphi} Let $\pi: (\mathcal{X}, X)\to
(B,0)$ be a complex analytic family such that for each $t\in B$ the complex structure
on $X_t$ is represented by Beltrami differential $\phi(t)$. Assume $X$ is equipped with
a fixed Hermitian metric.
After shrinking $B$ around $0$, the following hold for every $t\in B$.
\begin{enumerate}
\item The following homomorphism
\begin{align*}
g_t:\ker\p\pb\cap A^{p,q}(X)&\longrightarrow
\ker(\p\pb)^*\cap\im(\p+\theta_t)\pb_{\phi(t)}\cap A^{p+1,q+1}(X)\\
x_0&\longmapsto (\p+\theta_t)\pb_{\phi(t)}x_t,
\end{align*}
is surjective with
\[
\ker g_t=\ker\p\pb\cap\left(\ker(\p+\theta_t)\pb_{\phi(t)}+\im(\p\pb)^*\right)\cap
A^{p,q}(X),
\]
where $x_t$ is the unique solution of $x_t=x_0 -
(\p\pb)^*G_{BC}\big(\theta_t\pb_{\phi(t)}-\p i_{\phi(t)}\p \big) x_t$.
\item Let
\[
\check{g}_t:\mathcal{H}^{p,q}_{A}(X)\longrightarrow
\ker(\p\pb)^*\cap\im(\p+\theta_t)\pb_{\phi(t)}\cap A^{p+1,q+1}(X)
\]
be the restriction of $g_t$ on $\mathcal{H}^{p,q}_{A}(X)$. Then $\check{g}_t$ is
surjective with
\[
\ker\check{g}_t=\mathcal{H}^{p,q}_{A}(X)\cap\left(\ker(\p+\theta_t)\pb_{\phi(t)}+\im(\p\pb)^*\right).
\]
Moreover, we have
\begin{align*}
\dim\mathcal{H}^{p,q}_{A}(X)=&\dim\ker\p^*\cap\ker\pb^*\cap\ker(\p+\theta_t)\pb_{\phi(t)}\cap
A^{p,q}(X)\\+
&\dim \ker(\p\pb)^*\cap\im(\p+\theta_t)\pb_{\phi(t)}\cap A^{p+1,q+1}(X).
\end{align*}
\end{enumerate}
\end{proposition}
\begin{remark}
The last equality says exactly that the dimension of Aeppli obstructed forms in
$\mathcal{H}^{p,q}_{A}(X)$ coincides with the dimension of trivial Bott-Chern
deformations of $(p+1,q+1)$-forms. This reflects the relation between the
numerator $\ker\p\pb$ of Aeppli cohomology and the denominator $\im\p\pb$
of Bott--Chern cohomology.
\end{remark}

\begin{proof}$(1)$ Let $x\in A^{p,q}(X)$, then by \eqref{eq-green} we have
\begin{align*}
(\p+\theta_t)\pb_{\phi(t)}x=&\p\pb x+\theta_t\pb_{\phi(t)}x-\p i_{\phi(t)}\p x\\
=&\p\pb x+\mathcal{H}_{BC}\big(\theta_t\pb_{\phi(t)}-\p i_{\phi(t)}\p
\big)x+\square_{BC}G_{BC}\big(\theta_t\pb_{\phi(t)}-\p i_{\phi(t)}\p \big)x,
\end{align*}
thus in view of \eqref{eq-Hodge-kernels} we have
\[
(\p+\theta_t)\pb_{\phi(t)}x\in\ker(\p\pb)^*\Leftrightarrow \p\pb
x+\p\pb(\p\bar{\p})^*G_{BC}\big(\theta_t\pb_{\phi(t)}-\p i_{\phi(t)}\p \big) x=0.
\]
Assume $(\p+\theta_t)\pb_{\phi(t)}x\in\ker(\p\pb)^*$ and set $x_0=x+(\p\pb)^*G_{BC}\big(\theta_t\pb_{\phi(t)}-\p i_{\phi(t)}\p \big)
x\in\ker\p\pb$, then $x$ is a solution to the equation
\[
x=x_0 - (\p\pb)^*G_{BC}\big(\theta_t\pb_{\phi(t)}-\p i_{\phi(t)}\p \big) x.
\]
By \eqref{eq-green-commute}, this equation can be rewritten as
\[
x=x_0-G_A(\p\pb)^*\big(\theta_t\pb_{\phi(t)}-\p i_{\phi(t)}\p\big)x.
\]
Hence the contraction argument in the proof of
Proposition~\ref{prop-Aeppli-fixed-point}, with $x_0$ as the fixed inhomogeneous term,
shows that $x$ is uniquely determined by $x_0$; no harmonicity assumption on $x_0$ is
needed. This shows the surjectivity of $g_t$.

We claim: $\ker
g_t=\ker\p\pb\cap\left(\ker(\p+\theta_t)\pb_{\phi(t)}+\im(\p\pb)^*\right)\cap
A^{p,q}(X)$. In fact, obviously we have
$\ker
g_t\subseteq\ker\p\pb\cap\left(\ker(\p+\theta_t)\pb_{\phi(t)}+\im(\p\pb)^*\right)\cap
A^{p,q}(X)$. Conversely, let us consider the following surjective homomorphism
\begin{align*}
\ker&(\p+\theta_t)\pb_{\phi(t)}\longrightarrow
\ker\p\pb\cap\left(\ker(\p+\theta_t)\pb_{\phi(t)}+\im(\p\pb)^*\right)\\
&x\longmapsto x-(\p\pb)^*\p\pb G_Ax
=x-(\p\pb)^*G_{BC}\p\pb x=x+(\p\pb)^*G_{BC}(\theta_t\pb_{\phi(t)}-\p i_{\phi(t)}\p)x,
\end{align*}
whose kernel is $\ker(\p+\theta_t)\pb_{\phi(t)}\cap\im(\p\pb)^*=0$ by
Proposition~\ref{prop-Aeppli-fixed-point}. Its inverse is given by
\[
\ker\p\pb\cap\left(\ker(\p+\theta_t)\pb_{\phi(t)}+\im(\p\pb)^*\right)
\longrightarrow \ker(\p+\theta_t)\pb_{\phi(t)}:
x_0\longmapsto x_t,
\]
where $x_t$ is the unique solution of
\begin{equation}\label{eq-xt}
x_t=x_0 - (\p\pb)^*G_{BC}(\theta_t\pb_{\phi(t)}-\p i_{\phi(t)}\p) x_t.
\end{equation}
So let $x_0\in\ker\p\pb\cap\left(\ker(\p+\theta_t)\pb_{\phi(t)}+\im(\p\pb)^*\right)$
and $x_t$ be the unique solution of \eqref{eq-xt}, we must have $x_t\in
\ker(\p+\theta_t)\pb_{\phi(t)}\Rightarrow x_0\in\ker g_t$.

$(2)$ It follows immediately from $\ker
g_t=\ker\p\pb\cap\left(\ker(\p+\theta_t)\pb_{\phi(t)}+\im(\p\pb)^*\right)$ that
\[
\ker\check{g}_t=\mathcal{H}^{p,q}_{A}(X)\cap\left(\ker(\p+\theta_t)\pb_{\phi(t)}+\im(\p\pb)^*\right).
\]
To show $\check{g}_t$ is surjective it is enough to show
\begin{equation}\label{eq-Aeppli-quotient-isomorphism}
\begin{aligned}
&\frac{\mathcal{H}^{p,q}_{A}(X)}
{\mathcal{H}^{p,q}_{A}(X)\cap\left(\ker(\p+\theta_t)\pb_{\phi(t)}
+\im(\p\pb)^*\right)}\\
&\qquad\cong
\frac{\ker\p\pb\cap A^{p,q}(X)}
{\ker\p\pb\cap\left(\ker(\p+\theta_t)\pb_{\phi(t)}+\im(\p\pb)^*\right)
\cap A^{p,q}(X)}.
\end{aligned}
\end{equation}
With $W$ as in Lemma~\ref{lem-Aeppli-exact-projections}$(1)$, every element of
$\ker\p\pb\cap A^{p,q}(X)$ is a sum of an Aeppli harmonic form and
$x_0(w)$ for some $w\in W$. Equation~\eqref{eq-Aeppli-exact-fixed-point} and the
uniqueness in $(1)$ identify the solution defining $g_t(x_0(w))$ with
$w_t$. Since $(\p+\theta_t)\pb_{\phi(t)}w_t=0$, we have
$x_0(w)\in\ker g_t$. Hence
$\ker\p\pb\cap A^{p,q}(X)=\mathcal H_A^{p,q}(X)+\ker g_t$.
The natural map in \eqref{eq-Aeppli-quotient-isomorphism} is therefore
surjective; it is injective by its definition. Thus $\check g_t$ is
surjective.

For the dimension equality, the restriction of $\mathcal H_A$ gives an
isomorphism
\[
\ker d^*\cap\ker(\p+\theta_t)\pb_{\phi(t)}\cap A^{p,q}(X)
\xrightarrow{\;\cong\;}\ker\check g_t.
\]
Indeed, if $x$ belongs to the space on the left, then
$x-\mathcal H_Ax\in\im(\p\pb)^*$ by \eqref{eq-Hodge-kernels}, so
$\mathcal H_Ax\in\ker\check g_t$. The map is injective because
$\ker(\p+\theta_t)\pb_{\phi(t)}\cap\im(\p\pb)^*=0$ by
Proposition~\ref{prop-Aeppli-fixed-point}$(3)$. Conversely, if
$h\in\ker\check g_t$, write $h=x+z$ with
$x\in\ker(\p+\theta_t)\pb_{\phi(t)}$ and $z\in\im(\p\pb)^*$.
Since $h,z\in\ker d^*$, also $x\in\ker d^*$, and
$\mathcal H_Ax=h$. The rank--nullity theorem now gives the stated equality.
\end{proof}

\section{The jumping formulas for Bott-Chern and Aeppli cohomology}
Let $\pi: (\mathcal{X}, X)\to (B,0)$ be a complex analytic family such that for each
$t\in B$ the complex structure on $X_t$ is represented by Beltrami differential
$\phi(t)$. In this section, we prove jumping formulas for the deformed Bott-Chern and
Aeppli cohomology. These formulas precisely relate the canonical Bott-Chern/Aeppli
deformations of forms to the jumping behavior of $\dim H_{BC}^{p,q}(X_t)$ and
$\dim H_A^{p,q}(X_t)$ with respect to parameter $t$; these are also the dimensions
computed by the transported double complexes.

\subsection{$d^*$-closed representatives of the deformed Aeppli cohomology}
\begin{proposition}\label{prop-Aeppli-fixed-point}The following holds:
\begin{enumerate}
  \item For any $\sigma \in A^{p,q}(X)$, if $(\p+\theta_t)\pb_{\phi(t)} \sigma=0$ and
      $\p^*\sigma=\pb^*\sigma=0$, then we must have
\[
\sigma=\mathcal{H}_{A}\sigma - G_{A}(\p\bar{\p})^*(\theta_t\pb_{\phi(t)}-\p
i_{\phi(t)}\p)\sigma,
\]
where $\mathcal{H}_{A}: A^{p,q}(X)\to \mathcal{H}^{p,q}_{A}(X)$ is the projection
operator to harmonic space;
  \item For any fixed $\sigma_0\in \mathcal{H}^{p,q}_{A}(X)$ and small $t$, the
      equation
\begin{equation}\label{eq:kuranishi-A}
\sigma=\sigma_0 - G_{A}(\p\bar{\p})^*(\theta_t\pb_{\phi(t)}-\p i_{\phi(t)}\p)\sigma,
\end{equation}
has a unique solution.
  \item $\ker(\p+\theta_t)\pb_{\phi(t)}\cap\im(\p\bar{\p})^*=0$ for small $t$.
  \item For small $t$, the natural map
\[
\frac{\ker d^*\cap\ker(\p+\theta_t)\pb_{\phi(t)}\cap A^{p,q}(X)}
{\ker d^*\cap\big(\im(\p+\theta_t)+\im\pb_{\phi(t)}\big)\cap A^{p,q}(X)}
\longrightarrow H_A^{p,q}(X,d_{\phi(t)}+\theta_t)
\]
is an isomorphism.
\end{enumerate}
\end{proposition}
\begin{proof}$(1)$ follows from the Hodge decomposition:
\begin{align*}
\sigma =& \mathcal{H}_{A}\sigma + G_{A}\square_{A} \sigma\\
       =& \mathcal{H}_{A}\sigma + G_{A}(\p\bar{\p})^*\p\bar{\p} \sigma\\
       =& \mathcal{H}_{A}\sigma - G_{A}(\p\bar{\p})^*(\theta_t\pb_{\phi(t)}-\p
       i_{\phi(t)}\p)\sigma~,
\end{align*}
where we have used the fact that $\square_{A} \sigma=(\p\bar{\p})^*\p\bar{\p} \sigma$
if $\p^*\sigma=\pb^*\sigma=0$.\\
$(2)$ With the same $C^{k,\alpha}$-H\"older space and coefficient norms as in the
proof of Proposition~\ref{prop-unique small solution}, elliptic estimates for $G_A$
show that
$G_A(\p\pb)^*(\theta_t\pb_{\phi(t)}-\p i_{\phi(t)}\p)$ is bounded on this H\"older
space. Since $\phi(0)=0$ and $\theta_0=0$, its operator norm tends to zero as $t\to0$.
After shrinking $B$, we therefore have
\begin{equation}\label{eq-A-contraction}
\begin{aligned}
&\left\|G_A(\p\pb)^*(\theta_t\pb_{\phi(t)}-\p i_{\phi(t)}\p)\tau
\right\|_{k+\alpha}\\
&\qquad\leq C\big(\|\phi(t)\|_{k+\alpha}+\|\theta_t\|_{k+\alpha}\big)
\|\tau\|_{k+\alpha}
\leq\frac12\|\tau\|_{k+\alpha}
\end{aligned}
\end{equation}
for all $t\in B$. Consequently, the Neumann series
\[
\sigma_t=\sum_{N\geq0}
\left(-G_A(\p\pb)^*(\theta_t\pb_{\phi(t)}-\p i_{\phi(t)}\p)\right)^N\sigma_0
\]
converges in the $C^{k,\alpha}$-norm and gives a solution of \eqref{eq:kuranishi-A}.
As in part $(3)$ of Proposition~\ref{prop-unique small solution}, the map
\[
t\longmapsto -G_A(\p\pb)^*
(\theta_t\pb_{\phi(t)}-\p i_{\phi(t)}\p)
\]
is real analytic with values in the bounded operators on
$C^{k,\alpha}(X,\Lambda^{p,q}T^*X\otimes\C)$. The locally uniform convergence of
the Neumann series therefore shows that $\sigma_t$ is real analytic with values
in this Banach space. For smoothness,
applying $\square_A$ to \eqref{eq:kuranishi-A} and using that the range of
$(\p\pb)^*$ is orthogonal to $\mathcal H_A^{p,q}(X)$, we obtain
\[
\square_A\sigma=-(\p\pb)^*(\theta_t\pb_{\phi(t)}-\p i_{\phi(t)}\p)\sigma.
\]
Thus
\begin{equation}\label{eq-A-elliptic-regularity}
\square_A\sigma+(\p\pb)^*(\theta_t\pb_{\phi(t)}-\p i_{\phi(t)}\p)\sigma=0,
\end{equation}
which is an elliptic equation for small $t$, and hence $\sigma$ is smooth.

If $\sigma$ and
$\sigma'$ are two solutions and $\tau=\sigma-\sigma'$, then
\[
\tau=-G_A(\p\pb)^*(\theta_t\pb_{\phi(t)}-\p i_{\phi(t)}\p)\tau,
\]
so \eqref{eq-A-contraction} implies $\tau=0$. This proves uniqueness.\\
$(3)$ Assume
$\sigma\in\ker(\p+\theta_t)\pb_{\phi(t)}\cap\im(\p\pb)^*$. Then
$\mathcal H_A\sigma=0$, and $(1)$ gives
\[
\sigma=-G_A(\p\pb)^*(\theta_t\pb_{\phi(t)}-\p i_{\phi(t)}\p)\sigma.
\]
Thus $\sigma$ is the solution of \eqref{eq:kuranishi-A} with $\sigma_0=0$, and the
uniqueness in $(2)$ gives $\sigma=0$.

$(4)$ The map is well defined and injective by the definition of the quotient.
For any smooth $\sigma\in\ker((\p+\theta_t)\pb_{\phi(t)})$,
Lemma~\ref{lem-Aeppli-exact-projections}$(2)$, with its notation,
gives $w\in W$ such that
$\sigma-w_t\in\ker d^*\cap\ker((\p+\theta_t)\pb_{\phi(t)})$.
Since $w_t\in\im(\p+\theta_t)+\im\pb_{\phi(t)}$, the two forms
represent the same deformed Aeppli class. Thus the map is surjective.
\end{proof}

\subsection{Jumping of cohomology dimensions and domain of canonical deformations}
For any $t\in B$ and a vector subspace $V\subseteq \mathcal{H}_{BC}^{p,q}(X)$, we set
\begin{equation}\label{eq-V BC,t}
V_{BC,t}^{p,q}:=
\Big\{ \sigma_0\in V \mid  \sigma_t\in\ker (d_ {\phi(t)}+\theta_t),~\text{with}~
\sigma_t=\sigma_0 + G_{BC}A_t\sigma_t \Big\},
\end{equation}
where $A_t= \big((\p\pb)^*\p+ (\pb^*\p)\p^*+ \pb^* \big)\mathcal{L}_{\phi(t)}^{1,0}-
\big( (\pb^*\p)^*\pb^*+ \p^* \big)\theta_t$. When $V=\mathcal{H}_{BC}^{p,q}(X)$, it
follows from Proposition \ref{prop-unique small solution} that the following linear
mapping is an isomorphism
\begin{equation}\label{eq-kertoV}
V_{BC,t}^{p,q}\longrightarrow \ker(\p\pb)^*\cap\ker (d_ {\phi(t)}+\theta_t) \cap
A^{p,q}(X):\sigma_0\longmapsto \sigma_t,
\end{equation}
where $\sigma_t$ is the unique solution of $\sigma_t=\sigma_0 + G_{BC}A_t\sigma_t$.
This implies
\begin{equation}\label{eq-vtoV}
\begin{split}
v^{p,q}_{BC,t}:=&\dim H_{BC}^{p,q}(X)-\dim \ker (d_
{\phi(t)}+\theta_t)\cap\ker(\p\bar{\p})^*\cap A^{p,q}(X)\\
=&\dim H_{BC}^{p,q}(X)-\dim V_{BC,t}^{p,q}.
\end{split}
\end{equation}
Analogously, we set
\begin{definition}\label{def-W_tp,q-f_t}
For any $t\in B$ and a vector subspace $V\subseteq \mathcal{H}_{A}^{p,q}(X)$, we set
\begin{align*}
V_{A,t}^{p,q}:=
\left\{\sigma_0\in V \;\middle|\;
\begin{gathered}
\sigma_t\in\ker(\p+\theta_t)\pb_{\phi(t)},\\
\sigma_t=\sigma_0-
G_{A}(\p\bar{\p})^*(\theta_t\pb_{\phi(t)}-\p i_{\phi(t)}\p)\sigma_t
\end{gathered}
\right\},
\end{align*}
and
\begin{align*}
f_t^{p,q}: &V_{A,t}^{p,q} \longrightarrow \frac{\ker d^*\cap\ker
(\p+\theta_t)\pb_{\phi(t)} \cap A^{p,q}(X)}{\ker d^*\cap \big(\im (\p+\theta_t)+ \im
\pb_{\phi(t)}\big) \cap A^{p,q}(X)}\cong H_{A}^{p,q}(X,d_ {\phi(t)}+\theta_t),\\
&\sigma_0\longmapsto \sigma_t\quad\text{with}~\sigma_t=\sigma_0 -
G_{A}(\p\bar{\p})^*(\theta_t\pb_{\phi(t)}-\p i_{\phi(t)}\p)\sigma_t.
\end{align*}
Here the isomorphism identifying the target quotient with
$H_A^{p,q}(X,d_{\phi(t)}+\theta_t)$ is Proposition
\ref{prop-Aeppli-fixed-point}(4).
\end{definition}

By uniqueness in Proposition~\ref{prop-Aeppli-fixed-point}$(2)$, the following
linear mapping is injective for every $V\subseteq\mathcal H_A^{p,q}(X)$:
\begin{align*}
\tilde{f}_t^{p,q}: &V_{A,t}^{p,q} \longrightarrow \ker d^*\cap\ker
(\p+\theta_t)\pb_{\phi(t)} \cap A^{p,q}(X),\\
&\sigma_0\longmapsto \sigma_t,\quad\text{with}~\sigma_t=\sigma_0 -
G_{A}(\p\bar{\p})^*(\theta_t\pb_{\phi(t)}-\p i_{\phi(t)}\p)\sigma_t.
\end{align*}
When $V=\mathcal H_A^{p,q}(X)$, Proposition~\ref{prop-Aeppli-fixed-point}$(1)$
shows that $\tilde f_t^{p,q}$ is also surjective, hence an isomorphism for
small $t$. In this case,
\begin{equation}\label{eq-wt-Wt}
\begin{split}
v_{A,t}^{p,q}:=&\dim H_{A}^{p,q}(X)-\dim\ker(\p+\theta_t)\pb_{\phi(t)}\cap\ker d^*\cap
A^{p,q}(X)\\
=&\dim H_{A}^{p,q}(X) - \dim V_{A,t}^{p,q},
\end{split}
\end{equation}
and $f_t^{p,q}$ is surjective with $\ker f_t^{p,q}\cong \ker d^*\cap (\im
(\p+\theta_t)+ \im \pb_{\phi(t)})\cap A^{p,q}(X)$.
\subsection{The jumping formulas}
\begin{theorem}\label{thm-BCandA-jump-formula}
Let $\pi: (\mathcal{X}, X)\to (B,0)$ be a complex analytic family such that for each
$t\in B$ the complex structure on $X_t$ is represented by Beltrami differential
$\phi(t)$. Suppose $X$ is equipped with a fixed Hermitian metric.
Here and below, cohomology and harmonic spaces and obstruction dimensions in
bidegrees outside $\{0,\ldots,n\}^2$ are understood to be zero; the
corresponding Gram matrices are empty.
Then for each $0\leq p,q\leq n$, we have the jumping formula for
the deformed Bott-Chern cohomology:
\begin{equation}\label{eq-BCjump}
\dim H_{BC}^{p,q}(X)=\dim H_{BC}^{p,q}(X_t)+v^{p,q}_{BC,t}+v^{p-1,q-1}_{A,t},
\end{equation}
and the jumping formula for the deformed Aeppli cohomology:
\begin{equation}\label{eq-Ajump}
\dim H_{A}^{p,q}(X)=\dim H_{A}^{p,q}(X_t)+v^{n-q,n-p}_{BC,t}+v^{n-q-1,n-p-1}_{A,t}.
\end{equation}
\end{theorem}
\begin{proof}First, we know that
\[
H_{BC}^{p,q}(X_t)\cong H_{BC}^{p,q}(X,d_{\phi(t)}+\theta_t)
\cong\frac{\ker(\p\pb)^*\cap\ker (d_{\phi(t)}+\theta_t) \cap
A^{p,q}(X)}{\ker(\p\pb)^*\cap\im(\p+\theta_t)\pb_{\phi(t)} \cap A^{p,q}(X)},
\]
where the second isomorphism is Lemma~\ref{lem-ddbar*-closed-rep of deformed-BC-coho}.
It follows from this, \eqref{eq-vtoV} and Proposition~\ref{prop-kerppb*-imagep+ppbphi}
that
\begin{align*}
&\dim H_{BC}^{p,q}(X_t)\\
=&\dim
H_{BC}^{p,q}(X)-v^{p,q}_{BC,t}-\dim\ker(\p\pb)^*\cap\im(\p+\theta_t)\pb_{\phi(t)} \cap
A^{p,q}(X)\\
=&\dim H_{BC}^{p,q}(X)-v^{p,q}_{BC,t}
-\dim\mathcal{H}^{p-1,q-1}_{A}(X)\\
&+\dim\ker\p^*\cap\ker\pb^*\cap\ker(\p+\theta_t)\pb_{\phi(t)}
\cap A^{p-1,q-1}(X)\\
=&\dim H_{BC}^{p,q}(X)-v^{p,q}_{BC,t}-v^{p-1,q-1}_{A,t}.
\end{align*}
This is \eqref{eq-BCjump}. For \eqref{eq-Ajump}, since
\[
H_{BC}^{p,q}(X)\cong H_{A}^{n-q,n-p}(X),\quad H_{A}^{p,q}(X)\cong H_{A}^{q,p}(X),\quad
0\leq p,q\leq n,
\]
it follows from \eqref{eq-BCjump} that for each $0\leq p,q\leq n$,
\begin{align*}
\dim H_{A}^{n-q,n-p}(X)=&\dim H_{BC}^{p,q}(X)\\
=&\dim H_{BC}^{p,q}(X_t)+v^{p,q}_{BC,t}+v^{p-1,q-1}_{A,t}\\
=&\dim H_{A}^{n-q,n-p}(X_t)+v^{p,q}_{BC,t}+v^{p-1,q-1}_{A,t}.
\end{align*}
\eqref{eq-Ajump} follows from this by replacing $p, q$ with $n-q, n-p$ respectively.
\end{proof}

Set
\begin{align*}
h_{BC,t}^{p,q}=&\dim H_{BC}^{p,q}(X_t),\quad h_{BC}^{p,q}=\dim H_{BC}^{p,q}(X),\\
h_{A,t}^{p,q}=&\dim H_{A}^{p,q}(X_t),\quad h_{A}^{p,q}=\dim H_{A}^{p,q}(X).
\end{align*}
The canonical real analytic Bott--Chern (respectively, Aeppli) deformations of
$(p,q)$-forms are called unobstructed on $B$ when
$V_{BC,t}^{p,q}=\mathcal H_{BC}^{p,q}(X)$
(respectively, $V_{A,t}^{p,q}=\mathcal H_A^{p,q}(X)$) for every $t\in B$. We have the
following corollary.
\begin{corollary}In the situation of Theorem~\ref{thm-BCandA-jump-formula}, assume
$B$ is a small polydisc. Conditions below involving bidegrees outside
$\{0,\ldots,n\}^2$ are omitted.
\begin{enumerate}
  \item The Bott-Chern number $h_{BC,t}^{p,q}$ is independent of $t\in B$ if and only
      if the canonical real analytic Bott--Chern deformations of $(p,q)$-forms and the
      canonical real analytic Aeppli deformations of $(p-1,q-1)$-forms are unobstructed;
  \item The Aeppli number $h_{A,t}^{p,q}$ is independent of $t\in B$ if and only if
      the canonical real analytic Bott--Chern deformations of $(n-q,n-p)$-forms and the
      canonical real analytic Aeppli deformations of $(n-q-1,n-p-1)$-forms are
      unobstructed;
\end{enumerate}
\end{corollary}
\begin{proof}
By definition, the canonical real analytic Bott--Chern deformations of $(p,q)$-forms
are unobstructed on $B$ if and only if $v_{BC,t}^{p,q}=0$ for every $t\in B$, and the
corresponding statement for Aeppli deformations holds if and only if $v_{A,t}^{p,q}=0$
for every $t\in B$. Since both obstruction dimensions are nonnegative,
\eqref{eq-BCjump} shows that $h_{BC,t}^{p,q}=h_{BC}^{p,q}$ for every $t\in B$ if and
only if $v_{BC,t}^{p,q}=v_{A,t}^{p-1,q-1}=0$ for every $t\in B$, which proves $(1)$.
Similarly, \eqref{eq-Ajump} shows that $h_{A,t}^{p,q}=h_A^{p,q}$ for every $t\in B$ if
and only if $v_{BC,t}^{n-q,n-p}=v_{A,t}^{n-q-1,n-p-1}=0$ for every $t\in B$, which
proves $(2)$.
\end{proof}

\subsection{Semicontinuity in the real analytic Zariski topology}
\begin{proposition}\label{Prop-upper-continuous-vw}
For each $(p,q)\in \mathbb{N}\times \mathbb{N}$, $v^{p,q}_{BC,t}$ and $v^{p,q}_{A,t}$
defined by \eqref{eq-vtoV} and \eqref{eq-wt-Wt} are lower semi-continuous functions of
$t$ under the real analytic Zariski topology.
\end{proposition}
\begin{proof}
Choose a basis $\sigma_0^1,\ldots,\sigma_0^N$ of $\mathcal H_{BC}^{p,q}(X)$ and let
$\sigma_t^l$ be the unique solution of $\sigma_t^l=\sigma_0^l+G_{BC}A_t\sigma_t^l$. By
Proposition~\ref{prop-unique small solution}, each $\sigma_t^l$ is real analytic in
$t$. Put $F_l(t)=(d_{\phi(t)}+\theta_t)\sigma_t^l$ and form the $N\times N$ Gram matrix
\[
M_{BC}(t)=\big(\langle F_l(t),F_m(t)\rangle_{L^2}\big)_{l,m=1}^N.
\]
Its entries are real analytic in $t$ and $\bar t$. By \eqref{eq-V BC,t}, the nullity of
$M_{BC}(t)$ equals $\dim V_{BC,t}^{p,q}$. Thus, by \eqref{eq-vtoV},
$v_{BC,t}^{p,q}=\operatorname{rank}M_{BC}(t)$. Consequently $\{t\in
B:v_{BC,t}^{p,q}\leq k\}$ is the common zero set of the $(k+1)\times(k+1)$ minors of
$M_{BC}(t)$, hence is real analytic.

The same construction for Aeppli cohomology gives an analogous real analytic Gram
matrix $M_A(t)$ with $v_{A,t}^{p,q}=\operatorname{rank}M_A(t)$, and the same minor
conditions show the claimed lower semi-continuity.
\end{proof}

Recall from the introduction (Question \ref{question-jump-loci}) that the
Bott--Chern cohomology jump loci of $\pi$ are the subsets
\eqref{eq-jump-locus} of $B$.
\begin{theorem}\label{thm-real-analytic-BC-jump-locus}
Let $\pi: (\mathcal{X}, X)\to (B,0)$ be a holomorphic deformation of the compact
complex manifold $X$. Then for each $(p,q)$ and each integer $l$,
$J^{p,q}_{\mathrm{BC},l}(\pi)$ is a real analytic subset of $B$.
\end{theorem}
\begin{proof}[First proof]
Write $h_0^{p,q}=\dim H_{BC}^{p,q}(X)$.
By the jumping formula \eqref{eq-BCjump},
\[
J^{p,q}_{\mathrm{BC},l}(\pi)
=\{t\in B:v_{BC,t}^{p,q}+v_{A,t}^{p-1,q-1}\leq h_0^{p,q}-l\}.
\]
This set is empty when $h_0^{p,q}-l<0$, since both terms are nonnegative. Assume now
that $h_0^{p,q}-l\geq0$. Using the Gram matrices in
Proposition~\ref{Prop-upper-continuous-vw}, we can write
\[
J^{p,q}_{\mathrm{BC},l}(\pi)=
\bigcup_{\substack{a,b\in\mathbb Z_{\geq0}\\a+b\leq h_0^{p,q}-l}}
\left(
\{t\in B:\operatorname{rank}M_{BC}(t)\leq a\}
\cap
\{t\in B:\operatorname{rank}M_A(t)\leq b\}
\right).
\]
The first set in each intersection is the common zero set of all
$(a+1)\times(a+1)$ minors of $M_{BC}$, and the second is the common zero set of all
$(b+1)\times(b+1)$ minors of $M_A$. Hence each set is real analytic. Since finite
intersections and finite unions of real analytic subsets of $B$ are again real
analytic, $J^{p,q}_{\mathrm{BC},l}(\pi)$ is a real analytic subset of $B$.
\end{proof}
\begin{proof}[Second proof]
Fix the Hermitian metric on $X$. On $\Lambda^{p,q}T^*X$, for any $t\in B$ we define
\[
\begin{aligned}
\square_{BC,\rho_t}={}&
\bigl((\p+\theta_t)\pb_{\phi(t)}\bigr)
\bigl((\p+\theta_t)\pb_{\phi(t)}\bigr)^*\\
&+\bigl((\p+\theta_t)\pb_{\phi(t)}\bigr)^*
\bigl((\p+\theta_t)\pb_{\phi(t)}\bigr)\\
&+\bigl(\pb_{\phi(t)}^*(\p+\theta_t)\bigr)
\bigl(\pb_{\phi(t)}^*(\p+\theta_t)\bigr)^*\\
&+\bigl(\pb_{\phi(t)}^*(\p+\theta_t)\bigr)^*
\bigl(\pb_{\phi(t)}^*(\p+\theta_t)\bigr)\\
&+\pb_{\phi(t)}^*\pb_{\phi(t)}
+(\p+\theta_t)^*(\p+\theta_t).
\end{aligned}
\]
Then
\[
\ker\square_{BC,\rho_t}\big|_{A^{p,q}(X)}
=\ker(\p+\theta_t)\cap\ker\pb_{\phi(t)}
\cap\ker\bigl(((\p+\theta_t)\pb_{\phi(t)})^*\bigr).
\]
The elliptic Bott--Chern Hodge decomposition for the transported double
complex $\left(\p+\theta_t,\bar\p_{\phi(t)};A^{\bullet,\bullet}(X)\right)$ identifies this kernel with its Bott--Chern cohomology. By
Lemma~\ref{lem-transported-differential}, that cohomology is the ordinary
Bott--Chern cohomology of $X_t$. Hence
\[
\dim\ker\square_{BC,\rho_t}\big|_{A^{p,q}(X)}
=\dim H_{BC}^{p,q}(X_t).
\]
Moreover, we make the following observations:
\begin{itemize}
  \item $\Lambda^{p,q}T^*X$ has the real analytic complex vector bundle structure induced by
the complex atlas of $X$: in the local frames $dz^I\wedge d\bar z^J$, its transition
functions are products of entries of holomorphic Jacobian matrices and their
conjugates, and hence are real analytic in the underlying real coordinates.
  \item Each summand in the definition of $\square_{BC,\rho_t}$ has the form $LL^*$ or $L^*L$,
so the operator is nonnegative and formally self-adjoint. At $t=0$ it is the strongly
elliptic fourth-order Bott--Chern Laplacian $\square_{BC}$, and strong ellipticity
persists after shrinking $B$.
  \item In real analytic local coordinates on $X$ and real
analytic local trivializations of the bundle, the coefficients of
$\square_{BC,\rho_t}$ are smooth in $x$ and real analytic in $t$.
\end{itemize}
Yeung's resolvent-analyticity criterion and Zariski upper semicontinuity
theorem for real analytic families of nonnegative self-adjoint elliptic
operators \cite[Proposition~2 and Theorem~1]{Yeu23} then show that
\[
J^{p,q}_{\mathrm{BC},l}(\pi)
=\left\{t\in B:\dim\ker\square_{BC,\rho_t}\big|_{A^{p,q}(X)}
\geq l\right\}
\]
is a real analytic subset of $B$.
\end{proof}

\begin{corollary}\label{cor-ddbar-real-analytic-open}
Let $\pi:(\mathcal X,X)\to(B,0)$ be a holomorphic deformation of a compact complex
manifold of dimension $n$, with $B$ a connected sufficiently small polydisc.
Set $b_k(X)=\dim_{\mathbb C}H^k_{dR}(X;\mathbb C)$ and
$h^k_{BC}(X_t)=\sum_{p+q=k}h^{p,q}_{BC}(X_t)$; define $h^k_A(X_t)$
similarly. For the non-K\"ahlerness degrees
\[
\Delta^k(X_t):=h^k_{BC}(X_t)+h^k_A(X_t)-2b_k(X),
\qquad 0\leq k\leq 2n,
\]
each $\Delta^k(X_t)$ is upper semi-continuous in the real analytic
Zariski topology: for every integer $r$, the locus
$\{t\in B:\Delta^k(X_t)\geq r\}$ is real analytic. Consequently:
\begin{itemize}
\item The simultaneous vanishing of any collection of these degrees defines a
real analytic Zariski open subset of $B$.
\item There is a dense real analytic Zariski open subset of $B$ on which all
the degrees $\Delta^k(X_t)$ are constant and take their minimum values.
\end{itemize}
\end{corollary}
\begin{proof}
The Bott--Chern--Aeppli duality gives
$h^k_A(X_t)=h^{2n-k}_{BC}(X_t)$. Thus $\Delta^k(X_t)$ is a sum of
Bott--Chern numbers in degrees $k$ and $2n-k$ minus the constant $2b_k(X)$.
Its superlevel sets are finite unions of finite intersections of the jump
loci $J^{p,q}_{\mathrm{BC},l}(\pi)$, hence are real analytic by
Theorem~\ref{thm-real-analytic-BC-jump-locus}.

The simultaneous vanishing locus of any collection of the degrees is the
complement of the corresponding finite union of superlevel sets, hence is
real analytic Zariski open.

Fix $k$ and set $m_k:=\min_{t\in B}\Delta^k(X_t)$, which exists because
$\Delta^k(X_t)$ is a nonnegative integer. Then
\[
\{t\in B:\Delta^k(X_t)=m_k\}
=B\setminus\{t\in B:\Delta^k(X_t)\geq m_k+1\}.
\]
The set removed on the right is real analytic by the preceding paragraph and
is proper by the definition of $m_k$. A proper real analytic subset of the
connected real analytic manifold $B$ has empty interior (see \cite[p.~31]{Rui86}, \cite[Corollary~3.6]{CQ03} or \cite[p.~46]{Lee13}), so its complement is
dense \cite[\S2.3]{Kur62EDS}.
Hence the locus where $\Delta^k$ attains its minimum is a dense real
analytic Zariski open subset. Intersecting these finitely many subsets proves
the generic constancy assertion.
\end{proof}

\begin{remark}\label{rk-ddbar-bingener}
By the numerical criterion of Angella--Tomassini \cite[Theorems~A and B]{AT13},
$X_t$ satisfies the $\p\pb$-lemma precisely when all the non-K\"ahlerness degrees
vanish. Thus the $\p\pb$-lemma locus is real analytic Zariski open by Corollary
\ref{cor-ddbar-real-analytic-open}. Moreover, since the Betti numbers are constant
in the family,
\[
\sum_{k=0}^{2n}\Delta^k(X_t)
=2\left(\sum_{p,q=0}^{n}h^{p,q}_{BC}(X_t)
-\sum_{k=0}^{2n}b_k(X)\right),
\]
so its complement is the closed real analytic set
\[
S_{\p\pb}(\pi)
=\left\{t\in B:\sum_{p,q=0}^{n}h^{p,q}_{BC}(X_t)
\geq 1+\sum_{k=0}^{2n}b_k(X)\right\}.
\]
If one fiber satisfies the $\p\pb$-lemma, this complement is proper and hence has
empty interior in the connected real analytic manifold $B$, so the
$\p\pb$-lemma locus is dense. This recovers Bingener's Theorem~(6.5)
\cite[Theorem~(6.5), p.~533]{Bin83} from the Bott--Chern--Aeppli numerical
viewpoint. His hypotheses are more general: he considers proper smooth families
over real analytic spaces, without restricting the base to a small polydisc or
requiring it to be holomorphic; connectedness is needed only for the additional
density assertion.
\end{remark}

\section{Bott–Chern jump loci of the Iwasawa manifold}\label{sec-iwasawa}
\begin{example}\label{example Case III-(2)}
Case III-(2). Let $G$ be the matrix Lie group defined by
\[
G := \left\{
\left(
\begin{array}{ccc}
 1 & z^1 & z^3 \\
 0 &  1  & z^2 \\
 0 &  0  &  1
\end{array}
\right) \in \mathrm{GL}(3;\mathbb{C}) \mid z^1,\,z^2,\,z^3 \in\mathbb{C} \right\}\cong
\mathbb{C}^3,
\]
where the product is the one induced by matrix multiplication. This is usually called
the \emph{Heisenberg group}. Consider the discrete subgroup $\Gamma$ defined by
\[
\Gamma := \left\{
\left(
\begin{array}{ccc}
 1 & \omega^1 & \omega^3 \\
 0 &  1  & \omega^2 \\
 0 &  0  &  1
\end{array}
\right) \in G \mid \omega^1,\,\omega^2,\,\omega^3 \in\mathbb{Z}[\sqrt{-1}] \right\},
\]
The quotient $X=\Gamma\setminus G$ is called the \emph{Iwasawa manifold}. A basis of
$H^0(X,\Omega^1)$ is given by
\[
\varphi^1 = d z^1,~ \varphi^2 = d z^2,~ \varphi^3 = d z^3-z^1\,d z^2,
\]
and a dual basis $\theta^1, \theta^2, \theta^3\in H^0(X,T_X^{1,0})$ is given by
\[
\theta^1=\frac{\partial}{\partial z^1},~\theta^2=\frac{\partial}{\partial z^2} +
z^1\frac{\partial}{\partial z^3},~\theta^3=\frac{\partial}{\partial z^3}.
\]
The structure equation in terms of the basis $\{\varphi^1,\varphi^2,\varphi^3\}$ is
given by
\[
d\varphi^1=0,\quad d\varphi^2=0,\quad d\varphi^3=-\varphi^{12}.
\]
$X$ is equipped with the Hermitian metric
$\sum_{i=1}^3\varphi^i\otimes\bar{\varphi}^i$. The Beltrami differential of the
Kuranishi family of $X$ is (cf. \cite{Nak75})
\[
\phi(t) = \sum_{i=1}^3\sum_{\lambda=1}^2t_{i\lambda}\theta^i\bar{\varphi}^{\lambda} -
D\theta^3\bar{\varphi}^{3},~\text{with}~D=t_{11}t_{22}-t_{21}t_{12},
\]
and the Kuranishi space of $X$ is
\[
\mathcal{B}=\{t=(t_{11}, t_{12}, t_{21}, t_{22}, t_{31}, t_{32})\in \mathbb{C}^6\mid
|t_{i\lambda}|<\epsilon, i=1, 2, 3, \lambda=1,2 \},
\]
where $\epsilon>0$ is sufficiently small. Set
\[
\phi_1=\sum_{i=1}^3\sum_{\lambda=1}^2t_{i\lambda}\theta^i\bar{\varphi}^{\lambda},~
\phi_2 = -D\theta^3\bar{\varphi}^{3},
\]
then by direct computations, we have
\begin{align*}
&\mathcal{L}_{\phi_1}^{1,0}\varphi^1 =
\mathcal{L}_{\phi_1}^{1,0}\varphi^2=\mathcal{L}_{\phi_1}^{1,0}\bar{\varphi}^1=\mathcal{L}_{\phi_1}^{1,0}\bar{\varphi}^{2}=\mathcal{L}_{\phi_1}^{1,0}\bar{\varphi}^{3}=0,\\[5pt]
&\mathcal{L}_{\phi_1}^{1,0}\varphi^3 =
\sum_{\lambda=1}^2(t_{1\lambda}\varphi^2-t_{2\lambda}\varphi^1)\wedge\bar{\varphi}^{\lambda},~\mathcal{L}_{\phi_2}^{1,0}\varphi^i
=\mathcal{L}_{\phi_2}^{1,0}\bar{\varphi}^{i}=0,~i=1,2,3.
\end{align*}
\end{example}

In this case, the extension operator
$\rho_t:\Lambda^{p,q}\longrightarrow\Lambda_t^{p,q}$ is given by
\[
 \rho_t(\varphi^j)=\eta^j,\qquad
 \rho_t(\bar\varphi^j)=\sum_{k=1}^3 b^j_k\bar{\eta}^k,
\]
where
\begin{align*}
\eta^{j}=&e^{i_{\phi(t)}}\varphi^j=\varphi^j+\sum_{\lambda=1}^{2}t_{j\lambda}\bar{\varphi}^{\lambda}\
(j=1,2),\\
\eta^{3}=&e^{i_{\phi(t)}}\varphi^3=\varphi^{3}+\sum_{\lambda=1}^{2}t_{3\lambda}\bar{\varphi}^{\lambda}
-D\,\bar{\varphi}^{3},
 \\
\bar\varphi^j=&\sum_{k=1}^3 a^j_k\eta^k+\sum_{k=1}^3 b^j_k\bar{\eta}^k,
\end{align*}
where $a^j_k,b^j_k$ are functions in $t$ to be determined. Hence, if we write
$B=(b_k^j)$ and
\[
T=
\begin{pmatrix}
t_{11} & t_{12} & 0\\
t_{21} & t_{22} & 0\\
t_{31} & t_{32} & -D
\end{pmatrix},
\]
then the matrix representation of $\rho_t$ can be written in block form as
\begin{equation}\label{eq:Phi}
\rho_t
\begin{pmatrix}
\varphi^1\\
\varphi^2\\
\varphi^3\\
\bar{\varphi}^1\\
\bar{\varphi}^2\\
\bar{\varphi}^3
\end{pmatrix}
=
\begin{pmatrix}
I & T\\[2pt]
B\,\overline{T} & B
\end{pmatrix}
\begin{pmatrix}
\varphi^1\\
\varphi^2\\
\varphi^3\\
\bar{\varphi}^1\\
\bar{\varphi}^2\\
\bar{\varphi}^3
\end{pmatrix}.
\end{equation}
By using matrix notations, write $\varphi=(\varphi^1,\varphi^2,\varphi^3)^t$ and
$\eta=(\eta^1,\eta^2,\eta^3)^t$, then
\[
B=\left(I-\overline{T}T\right)^{-1}.
\]
Indeed, since
\[
\eta=\varphi+T\bar\varphi,
\qquad
\bar\eta=\bar\varphi+\overline{T}\varphi,
\]
we have
\[
\bar\eta
=
\overline{T}\eta
+
\left(I-\overline{T}T\right)\bar\varphi,
\]
and hence
\[
\bar\varphi
=
-\left(I-\overline{T}T\right)^{-1}
\overline{T}\eta
+
\left(I-\overline{T}T\right)^{-1}\bar\eta.
\]

Moreover, from $B=\left(I-\overline{T}T\right)^{-1}$, we have
\[
I+TB\overline{T}=\left(I-T\overline{T}\right)^{-1}=\overline{B}.
\]
Let
\begin{align*}
p_{11}
&=
1-\bar t_{11}t_{11}-\bar t_{12}t_{21},\\
p_{12}
&=
-\bar t_{11}t_{12}-\bar t_{12}t_{22},\\
p_{21}
&=
-\bar t_{21}t_{11}-\bar t_{22}t_{21},\\
p_{22}
&=
1-\bar t_{21}t_{12}-\bar t_{22}t_{22},
\end{align*}
and
\begin{align*}
q_1
&=
\overline{D}t_{31}
-\bar t_{31}t_{11}
-\bar t_{32}t_{21},\\
q_2
&=
\overline{D}t_{32}
-\bar t_{31}t_{12}
-\bar t_{32}t_{22}.
\end{align*}
Then
\[
I-\overline{T}T
=
\begin{pmatrix}
p_{11}&p_{12}&0\\
p_{21}&p_{22}&0\\
q_1&q_2&1-|D|^2
\end{pmatrix}.
\]
Set
\[
\Delta:=p_{11}p_{22}-p_{12}p_{21}=1-\bar{t}_{11}t_{11}-\bar{t}_{12}t_{21}
-\bar{t}_{21}t_{12}-\bar{t}_{22}t_{22}+|D|^2.
\]
Then
\[
B=\left(I-\overline{T}T\right)^{-1}
=
\begin{pmatrix}
\dfrac{p_{22}}{\Delta}
&
-\dfrac{p_{12}}{\Delta}
&
0
\\[10pt]
-\dfrac{p_{21}}{\Delta}
&
\dfrac{p_{11}}{\Delta}
&
0
\\[10pt]
\dfrac{q_2p_{21}-q_1p_{22}}
{\bigl(1-|D|^2\bigr)\Delta}
&
\dfrac{q_1p_{12}-q_2p_{11}}
{\bigl(1-|D|^2\bigr)\Delta}
&
\dfrac{1}{1-|D|^2}
\end{pmatrix}.
\]

Let
\[
\mathcal{T}
=
\begin{pmatrix}
I & T\\
\overline{T} & I
\end{pmatrix},
\]
then
\[
\mathcal{T}^{-1}
=
\begin{pmatrix}
I+T\left(I-\overline{T}T\right)^{-1}\overline{T}
&
-T\left(I-\overline{T}T\right)^{-1}
\\[4pt]
-\left(I-\overline{T}T\right)^{-1}\overline{T}
&
\left(I-\overline{T}T\right)^{-1}
\end{pmatrix}
=
\begin{pmatrix}
I+TB\overline{T}& -TB\\
-B\overline{T}& B
\end{pmatrix},
\]
which implies
\[
\begin{pmatrix}
I & T\\
B\,\overline{T} & B
\end{pmatrix}^{-1}
=(\begin{pmatrix}
I & 0\\
0 & B
\end{pmatrix}
\begin{pmatrix}
I & T\\
\overline{T} & I
\end{pmatrix})^{-1}
=\begin{pmatrix}
I+TB\overline{T}& -T \\
-B\overline{T}& I
\end{pmatrix}
=\begin{pmatrix}
\overline{B} & -T \\
-B\overline{T}& I
\end{pmatrix}.
\]
So we get (set $t_{13}=t_{23}=0$ and $t_{33}=-D$)
\begin{equation}\label{eq-rho-inverse-1}
 \rho_t^{-1}(\varphi^i) = \sum_{j=1}^{3} \overline{b_{j}^{i}} \varphi^j -
 \sum_{j=1}^{3} t_{ij} \bar{\varphi}^j,
\end{equation}
and
\begin{equation}\label{eq-rho-inverse-2}
\rho_t^{-1}(\bar{\varphi}^i) = - \sum_{j,\ell=1}^{3} b_{\ell}^{i} \overline{t_{\ell j}}
\, \varphi^j + \bar{\varphi}^i, \quad i = 1, 2, 3.
\end{equation}
As a consequence, we have
\begin{align*}
\rho_t^{-1}(\varphi^{12})
={}&
\sum_{1\leq j<k\leq 3}
\left(
\overline{b_j^1}\,\overline{b_k^2}
-
\overline{b_k^1}\,\overline{b_j^2}
\right)\varphi^{jk}
+
\sum_{j,k=1}^{3}
\left(
t_{1k}\overline{b_j^2}
-
\overline{b_j^1}t_{2k}
\right)
\varphi^{j\bar{k}}
\\
&+
\sum_{1\leq j<k\leq 3}
\left(
t_{1j}t_{2k}-t_{1k}t_{2j}
\right)\bar\varphi^{jk}\\
={}&\varphi^{12}+\sum_{j,k=1}^{2}
\left(
t_{1k}\overline{b_j^2}
-
\overline{b_j^1}t_{2k}
\right)
\varphi^{j\bar{k}} +D\bar\varphi^{12},
\end{align*}
and
\begin{align*}
\rho_t^{-1}(\bar\varphi^{12})
={}&
\rho_t^{-1}(\bar\varphi^1)
\wedge
\rho_t^{-1}(\bar\varphi^2)
\\
={}&
\sum_{1\leq j<k\leq3}
\sum_{\ell,m=1}^{3}
\left(
b_\ell^1b_m^2\,
\overline{t_{\ell j}}\,
\overline{t_{mk}}
-
b_\ell^1b_m^2\,
\overline{t_{\ell k}}\,
\overline{t_{mj}}
\right)\varphi^{jk}
\\
&+
\sum_{j,\ell=1}^{3}
b_\ell^2\overline{t_{\ell j}}\,
\varphi^j\wedge\bar\varphi^1
-
\sum_{j,\ell=1}^{3}
b_\ell^1\overline{t_{\ell j}}\,
\varphi^j\wedge\bar\varphi^2
+
\bar\varphi^{12}\\
={}&\sum_{1\leq j<k\leq3}
\Big(
(B\overline{T})^1_j(B\overline{T})^2_k
-
(B\overline{T})^1_k(B\overline{T})^2_j
\Big)\varphi^{jk}
\\
&+
\sum_{j,\ell=1}^{3}
b_\ell^2\overline{t_{\ell j}}\,
\varphi^j\wedge\bar\varphi^1
-
\sum_{j,\ell=1}^{3}
b_\ell^1\overline{t_{\ell j}}\,
\varphi^j\wedge\bar\varphi^2
+
\bar\varphi^{12}\\
={}&\frac{\overline{D}}{\Delta}\varphi^{12}
+
\sum_{j,\ell=1}^{2}
b_\ell^2\overline{t_{\ell j}}\,
\varphi^j\wedge\bar\varphi^1
-
\sum_{j,\ell=1}^{2}
b_\ell^1\overline{t_{\ell j}}\,
\varphi^j\wedge\bar\varphi^2
+
\bar\varphi^{12}.
\end{align*}

Set $d_{\rho_t}=\rho_t^{-1}d\rho_t\varphi^1$, then we have
\begin{equation}\label{eq-drhot}
d_{\rho_t}
\begin{pmatrix}
\varphi^1\\
\varphi^2\\
\varphi^3\\
\bar{\varphi}^1\\
\bar{\varphi}^2\\
\bar{\varphi}^3
\end{pmatrix}
=\rho_t^{-1}d
\begin{pmatrix}
I & T\\[2pt]
B\,\overline{T} & B
\end{pmatrix}
\begin{pmatrix}
\varphi^1\\
\varphi^2\\
\varphi^3\\
\bar{\varphi}^1\\
\bar{\varphi}^2\\
\bar{\varphi}^3
\end{pmatrix}
=\begin{pmatrix}
I & T\\[2pt]
B\,\overline{T} & B
\end{pmatrix}\begin{pmatrix}
0\\
0\\
-\rho_t^{-1}\varphi^{12}\\
0\\
0\\
-\rho_t^{-1}\bar{\varphi}^{12}
\end{pmatrix}.
\end{equation}
\begin{lemma}\label{lem-drho}
\[
d_{\rho_t}\varphi^1
=
d_{\rho_t}\varphi^2
=
d_{\rho_t}\bar\varphi^1
=
d_{\rho_t}\bar\varphi^2
=0,
\]
and
\begin{align*}
d_{\rho_t}\varphi^3
={}&-\rho_t^{-1}\varphi^{12}+D\rho_t^{-1}\bar{\varphi}^{12}\\
={}&
-\frac{1-|D|^2}{\Delta}\,\varphi^{12}
+t_{21}\varphi^{1\bar{1}}
+t_{22}\varphi^{1\bar{2}}
\nonumber\\
&-
t_{11}\varphi^{2\bar{1}}
-t_{12}\varphi^{2\bar{2}}.\\
d_{\rho_t}\bar\varphi^3
={}&-(B\overline{T})^3_3\rho_t^{-1}\varphi^{12}-b^3_3\rho_t^{-1}\bar{\varphi}^{12}\\
={}&\dfrac{\overline{D}}{1-|D|^2}\rho_t^{-1}\varphi^{12}-\dfrac{1}{1-|D|^2}\rho_t^{-1}\bar{\varphi}^{12}\\
={}&
-\bar\varphi^{12}
+\Gamma_{11}\,
 \varphi^{1\bar{1}}
+\Gamma_{12}\,
 \varphi^{1\bar{2}}
\nonumber\\
&+
\Gamma_{21}\,
 \varphi^{2\bar{1}}
+\Gamma_{22}\,
 \varphi^{2\bar{2}},
\end{align*}
where
\[
\Gamma
=
\begin{pmatrix}
\Gamma_{11}& \Gamma_{12}\\
\Gamma_{21}& \Gamma_{22}
\end{pmatrix}
=
\dfrac{\overline{D}}{1-|D|^2}
\begin{pmatrix}
-t_{21}&-t_{22}\\
t_{11}&t_{12}
\end{pmatrix}-\frac{1}{\Delta}
\begin{pmatrix}
\bar{t}_{11}&\bar{t}_{21}\\
\bar{t}_{12}&\bar{t}_{22}
\end{pmatrix}
\begin{pmatrix}
-p_{21}&-p_{22}\\
p_{11}&p_{12}
\end{pmatrix}.
\]
\end{lemma}
\begin{proof}
Indeed, put
\[
\tau=
\begin{pmatrix}
t_{11}&t_{12}\\
t_{21}&t_{22}
\end{pmatrix},
\qquad
\beta=
\begin{pmatrix}
b_1^1&b_2^1\\[2pt]
b_1^2&b_2^2
\end{pmatrix},
\qquad
J=
\begin{pmatrix}
0&-1\\[2pt]
1&0
\end{pmatrix}.
\]
Then coefficients of $\varphi^{j\bar{k}}$ in $\rho_t^{-1}(\varphi^{12})$ is
\[
t_{1k}\overline{b_j^2}-\overline{b_j^1}t_{2k}
=
\Bigl(
\overline{\beta}^{\,t}\cdot J\cdot\tau
\Bigr)_{jk}
\]
and coefficients of $\varphi^{j\bar{k}}$ in $\rho_t^{-1}(\bar\varphi^{12})$ is
\[
\Bigl(
\bar{\tau}^{t}\cdot\beta^t\cdot J
\Bigr)_{jk}=
\begin{cases}
 \sum_{\ell=1}^{2}
b_\ell^2\overline{t_{\ell j}}=b_1^2\overline{t_{1 j}}+b_2^2\overline{t_{2 j}},&k=1,\\
-\sum_{\ell=1}^{2}
b_\ell^1\overline{t_{\ell j}}=-(b_1^1\overline{t_{1 j}}+b_2^1\overline{t_{2 j}}),&k=2.
\end{cases}
\]
It follows that coefficients of $\varphi^{j\bar{k}}$ in
\[
d_{\rho_t}\varphi^3=-\rho_t^{-1}\varphi^{12}+D\rho_t^{-1}\bar{\varphi}^{12}
\]
is given by the $(j,k)$-th entry of
\begin{align*}
-\overline{\beta}^{\,t}\cdot J\cdot\tau+D\bar{\tau}^{t}\cdot\beta^t\cdot J
&=-(I+\overline{\tau}^{\,t}\beta^t\tau^t)\cdot
J\cdot\tau+D\bar{\tau}^{t}\cdot\beta^t\cdot J\\
&=-J\tau-\overline{\tau}^{\,t}\beta^t\cdot DJ +D\bar{\tau}^{t}\beta^t J \\
&=-J\tau=
\begin{pmatrix}
t_{21}&t_{22}\\
-t_{11}&-t_{12}
\end{pmatrix},
\end{align*}
where we have used the fact
$\overline{\beta}^{\,t}=I+\overline{\tau}^{\,t}\beta^t\tau^t$ and $\tau^t J\tau=D\,J$.
Similarly, coefficients of $\varphi^{j\bar{k}}$ in
\[
d_{\rho_t}\bar\varphi^3=\dfrac{\overline{D}}{1-|D|^2}\rho_t^{-1}\varphi^{12}-\dfrac{1}{1-|D|^2}\rho_t^{-1}\bar{\varphi}^{12}
\]
is given by the $(j,k)$-th entry of
\begin{align*}
&\dfrac{\overline{D}}{1-|D|^2}\overline{\beta}^{\,t}\cdot J\cdot\tau-
\dfrac{1}{1-|D|^2}\bar{\tau}^{t}\cdot\beta^t\cdot J\\
=&\dfrac{\overline{D}}{1-|D|^2}(I+\overline{\tau}^{\,t}\beta^t\tau^t)J\tau
-\dfrac{1}{1-|D|^2}\bar{\tau}^{t}\beta^t J\\
=&\dfrac{\overline{D}}{1-|D|^2}J\tau-\bar{\tau}^{t}\beta^t J\\
=&\dfrac{\overline{D}}{1-|D|^2}
\begin{pmatrix}
-t_{21}&-t_{22}\\
t_{11}&t_{12}
\end{pmatrix}-\frac{1}{\Delta}
\begin{pmatrix}
\bar{t}_{11}&\bar{t}_{21}\\
\bar{t}_{12}&\bar{t}_{22}
\end{pmatrix}
\begin{pmatrix}
-p_{21}&-p_{22}\\
p_{11}&p_{12}
\end{pmatrix}.
\end{align*}
\end{proof}
\begin{remark}\label{rk:rzext}
Note that the above computations is related to Angella's paper \cite{Ang13} in the
following way: in \cite[Sec.\,4.]{Ang13}, the frame of $(1,0)$-forms
$\varphi^1_t,\varphi^2_t,\varphi^3_t$ for $X_t$ are the same to ours, i.e.
\[
\rho_t(\varphi^j)=\varphi^j_t,
\]
but the frame of $(0,1)$-forms $\bar{\varphi}^1_t,\bar{\varphi}^2_t,\bar{\varphi}^3_t$
are different to
$\rho_t(\bar{\varphi}^1),\rho_t(\bar{\varphi}^2),\rho_t(\bar{\varphi}^3)$. In fact, by
using \eqref{eq:Phi} we have (use the shorthand:
$\bar{\varphi}=(\bar{\varphi}^1,\bar{\varphi}^2,\bar{\varphi}^3)^t$)
\begin{equation}\label{eq:rhotphit}
\rho_t
\begin{pmatrix}
\varphi \\
\bar{\varphi}
\end{pmatrix}
=
\begin{pmatrix}
I & 0\\
0 & B
\end{pmatrix}
\begin{pmatrix}
I & T\\
\overline{T} & I
\end{pmatrix}
\begin{pmatrix}
\varphi \\
\bar{\varphi}
\end{pmatrix}
=
\begin{pmatrix}
I & 0\\
0 & B
\end{pmatrix}
\begin{pmatrix}
\varphi_t \\
\bar{\varphi}_t
\end{pmatrix}.
\end{equation}
On the other hand, it follows from the formula for $d_{\rho_t}\varphi$ in Lemma
\ref{lem-drho} and the fact $d\varphi_t=\rho_td_{\rho_t}\varphi$ that if
\[
\begin{aligned}
d\varphi_t^3=&\sigma_{12}\,\varphi_t^1\wedge\varphi_t^2 \\
&\quad+\sigma_{1\bar{1}}\,\varphi_t^1\wedge\bar{\varphi}_t^1
+\sigma_{1\bar{2}}\,\varphi_t^1\wedge\bar{\varphi}_t^2 \\
&\quad+\sigma_{2\bar{1}}\,\varphi_t^2\wedge\bar{\varphi}_t^1
+\sigma_{2\bar{2}}\,\varphi_t^2\wedge\bar{\varphi}_t^2,
\end{aligned}
\]
then $\sigma_{12}=-\frac{1-\lvert D\rvert^{2}}{\Delta}$ and
\begin{align*}
\begin{pmatrix}
\sigma_{1\bar{1}} & \sigma_{1\bar{2}} \\
\sigma_{2\bar{1}} & \sigma_{2\bar{2}}
\end{pmatrix}
&=
\begin{pmatrix}
t_{21} & t_{22} \\
-t_{11} & -t_{12}
\end{pmatrix}
\overbrace{\left(I-\bar{\tau}\tau\right)^{-1}}^{=\beta}
=
\begin{pmatrix}
t_{21} & t_{22} \\
-t_{11} & -t_{12}
\end{pmatrix}\cdot
\frac{1}{\Delta}
\begin{pmatrix}
p_{22}&-p_{12}\\
-p_{21}&p_{11}
\end{pmatrix}\\
&=\frac{1}{\Delta}
\begin{pmatrix}
t_{21} & t_{22} \\
-t_{11} & -t_{12}
\end{pmatrix}\begin{pmatrix}
1-\bar t_{21}t_{12}-\bar t_{22}t_{22}&\bar t_{11}t_{12}+\bar t_{12}t_{22}\\
\bar t_{21}t_{11}+\bar t_{22}t_{21}&1-\bar t_{11}t_{11}-\bar t_{12}t_{21}
\end{pmatrix}\\
&=
\frac{1}{\Delta}
\begin{pmatrix}
t_{21}+\bar{t}_{21}D & t_{22}-\bar{t}_{11}D \\
-t_{11}+\bar{t}_{22}D & -t_{12}-\bar{t}_{12}D
\end{pmatrix}.
\end{align*}
Furthermore, $d\varphi_t^1=d\varphi_t^2=0$. Note also that
$\bar{\varphi}^j_t=e^{i_{\phi(t)}\mid
i_{\overline{\phi(t)}}}\bar{\varphi}^j=e^{i_{\overline{\phi(t)}}}\bar{\varphi}^j$ where
$e^{i_{\phi(t)}\mid i_{\overline{\phi(t)}}}$ is the extension operator introduced by
Rao-Zhao, see \cite{RZ15,RZ18}.
\end{remark}

Now, we are ready to compute the Bott-Chern cohomology jump loci
$J^{p,q}_{\mathrm{BC},l}(\pi)$ for the Kuranishi family $\pi: (\mathcal{X}, X) \to
(\mathcal{B}, 0)$.

Let $Q:=\textrm{tr}(\bar{\tau}\tau)=\bar{t}_{11}t_{11}+\bar{t}_{12}t_{21}
+\bar{t}_{21}t_{12}+\bar{t}_{22}t_{22}$, then $\Delta=1-(Q-|D|^2)$ and
\[
\frac{1-|D|^2}{\Delta}=(1-|D|^2)\sum_k(Q-|D|^2)^k=\sum_kf_k,
\]
where each $f_k$ is a homogenous polynomial of degree $k$ in $\C[\,t,\bar{t}\,]$ with
\[
f_0=1,\quad f_2=Q,\quad\text{and}\quad f_k=0~\text{for~odd}~k.
\]
Similarly, we may write $\Gamma_{ij}=\sum_k\Gamma_{ij}^k$ where each $\Gamma_{ij}^k$ is
a homogenous polynomial of degree $k$ in $\C[\,t,\bar{t}\,]$ with $\Gamma_{ij}^k=0$ for
even $k$ and
\[
\begin{pmatrix}
\Gamma_{11}^1& \Gamma_{12}^1\\
\Gamma_{21}^1& \Gamma_{22}^1
\end{pmatrix}
=
\begin{pmatrix}
-\bar{t}_{21} & \bar{t}_{11} \\
-\bar{t}_{22} & \bar{t}_{12}
\end{pmatrix}.
\]

To determine $\dim H_{BC}^{p,q}(X_t)$, according to \eqref{eq-BCjump}, we need to know
$v^{p,q}_{BC,t}$, or equivalently, $\dim V_{BC,t}^{p,q}$. Recall
\[
V_{BC,t}^{p,q}:=
\Big\{ \sigma_0\in \mathcal{H}_{BC}^{p,q}(X) \mid  \sigma_t\in\ker (d_
{\phi(t)}+\theta_t),~\text{with}~
\sigma_t=\sigma_0 + G_{BC}A_t\sigma_t \Big\},
\]
where $A_t= \big((\p\pb)^*\p+ (\pb^*\p)\p^*+ \pb^* \big)\mathcal{L}_{\phi(t)}^{1,0}-
\big( (\pb^*\p)^*\pb^*+ \p^* \big)\theta_t=\sum_{j\geq1} A_j$, where each $A_j$ is an
operator valued homogenous polynomial of degree $j$ in $\C[\,t,\bar{t}\,]$. So the
canonical real analytic Bott-Chern deformation of any $\sigma_0\in
\mathcal{H}_{BC}^{p,q}(X)$ is given by
\[
\sigma_t=\sum_k \sigma_k,\quad\text{where}\quad \sigma_k=\sum_j G_{BC}A_j\sigma_{k-j}.
\]

Since $d_{\rho_t}=d_{\phi(t)}+\theta_t=(\p+\theta_t)+\pb_{\phi(t)}$, it follows from
Lemma \ref{lem-drho} that
\begin{align*}
(\p+\theta_t)\varphi^3={}&-\frac{1-|D|^2}{\Delta}\,\varphi^{12},\\
\pb_{\phi(t)}\varphi^3
={}&
t_{21}\varphi^{1\bar{1}}
+t_{22}\varphi^{1\bar{2}}
-t_{11}\varphi^{2\bar{1}}
-t_{12}\varphi^{2\bar{2}},\\
\pb_{\phi(t)}\bar\varphi^3={}&-\bar\varphi^{12},\\
(\p+\theta_t)\bar\varphi^3={}&
\Gamma_{11}\,
 \varphi^{1\bar{1}}
+\Gamma_{12}\,
 \varphi^{1\bar{2}}+
\Gamma_{21}\,
 \varphi^{2\bar{1}}
+\Gamma_{22}\,
 \varphi^{2\bar{2}},
\end{align*}
which implies
\begin{align*}
\theta_t\varphi^3={}&\Big(1-\frac{1-|D|^2}{\Delta}\Big) \varphi^{12}
=-\sum_{k\geq2}f_k\varphi^{12},\\
\mathcal{L}_{\phi(t)}^{1,0}\varphi^3={}&-t_{21}\varphi^{1\bar{1}}
-t_{22}\varphi^{1\bar{2}}
+t_{11}\varphi^{2\bar{1}}
+t_{12}\varphi^{2\bar{2}},\\
\mathcal{L}_{\phi(t)}^{1,0}\bar\varphi^3={}&0,\\
\theta_t\bar\varphi^3={}&\Gamma_{11}\,
 \varphi^{1\bar{1}}
+\Gamma_{12}\,
 \varphi^{1\bar{2}}+
\Gamma_{21}\,
 \varphi^{2\bar{1}}
+\Gamma_{22}\,
 \varphi^{2\bar{2}},
\end{align*}

Let us now consider canonical real analytic Bott-Chern deformations.
\begin{itemize}
\item
$\mathcal{H}_{BC}^{1,0}(X)=\mathbb{C}\{\varphi^{1},\varphi^{2}\}$;
\item
$\mathcal{H}_{BC}^{2,0}(X)=\mathbb{C}\{\varphi^{12},\varphi^{13},\varphi^{23} \}$;
\item
$\mathcal{H}_{BC}^{2,2}(X)=\mathbb{C}\{\varphi^{12\overline{23}},\varphi^{23\overline{23}},\varphi^{13\overline{23}},
\varphi^{12\overline{13}},\varphi^{23\overline{13}},\varphi^{13\overline{13}},\varphi^{23\overline{12}},\varphi^{13\overline{12}}\}$.
\end{itemize}

For $(p,q)=(1,0)$. Let $\sigma_0 = a_{1}\varphi^{1} +a_{2}\varphi^{2}$, we have
\[
\mathcal{L}_{\phi_1}^{1,0}\sigma_0=\theta_1\sigma_0=0\Longrightarrow
A_1\sigma_0=0\Longrightarrow \sigma_1=G_{BC}A_1\sigma_0=0.
\]
Inductively, for all $k\geq1$ we have $\sigma_k=\sum_jG_{BC}A_j\sigma_{k-j}=0$ since
$A_k \sigma_0=0$. It follows that
\begin{itemize}
  \item $\sigma_t=\sigma_0\in\ker d_{\rho_t}$ and
      $V_{BC,t}^{1,0}=\mathcal{H}_{BC}^{1,0}(X)$ for any $t\in \mathcal{B}$;
  \item $v_{BC,t}^{1,0}=\dim H_{BC}^{1,0}(X)-\dim V_{BC,t}^{1,0}=0$;
  \item $\dim H_{BC}^{1,0}(X_t)=\dim H_{BC}^{1,0}(X)-v_{BC,t}^{1,0}=2$ for any $t\in
      \mathcal{B}$.
\end{itemize}
The case for $(p,q)\neq(2,0)$ or $(2,2)$ can be treated in the same way.

For $(p,q)=(2,0)$. Let $\sigma_0 =
a_{12}\varphi^{12}+a_{13}\varphi^{13}+a_{23}\varphi^{23}$, we have
\[
\mathcal{L}_{\phi_1}^{1,0}\sigma_0=-(a_{13}t_{11}+a_{23}t_{21})\varphi^{12\bar{1}}
-(a_{13}t_{12}+a_{23}t_{22})\varphi^{12\bar{2}},
\]
and $\theta_1\sigma_0=f_1\varphi^{12}=0$ which implies
\[
A_1\sigma_0=\big((\p\pb)^*\p+ (\pb^*\p)\p^*+ \pb^*
\big)\mathcal{L}_{\phi_1}^{1,0}\sigma_0- \big( (\pb^*\p)^*\pb^*+ \p^*
\big)\theta_1\sigma_0
=0,
\]
where we have used the fact that
$\varphi^{12\bar{1}},\varphi^{12\bar{2}}\in\ker\pb^*\cap\ker\p\cap\ker(\pb^*\p)\p^*$.
As a result,
\[
\sigma_1=G_{BC}A_1\sigma_0=0.
\]
Next, since $\mathcal{L}_{\phi_2}^{1,0}\sigma_0=0$ and $\theta_2\varphi^3
=-f_2\varphi^{12}\Longrightarrow\theta_2\sigma_0=0$, we get
\[
A_2\sigma_0=\big((\p\pb)^*\p+ (\pb^*\p)\p^*+ \pb^*
\big)\mathcal{L}_{\phi_2}^{1,0}\sigma_0- \big( (\pb^*\p)^*\pb^*+ \p^*
\big)\theta_2\sigma_0
=0,
\]
and
\[
\sigma_2=G_{BC}A_2\sigma_0+G_{BC}A_1\sigma_1=0.
\]
In general, since $\mathcal{L}_{\phi_k}^{1,0}\sigma_0=0$ and $\theta_k\sigma_0=0$ for
$k\geq3$, we get inductively that $\sigma_k=\sum_jG_{BC}A_j\sigma_{k-j}=0$ for all
$k\geq1$. It follows that
\begin{itemize}
  \item $\sigma_t=\sigma_0$ for any $t\in \mathcal{B}$ and
  \begin{align*}
  d_{\rho_t}\sigma_t={}&d_{\rho_t}\sigma_0\\
  ={}&a_{13}(t_{11}\varphi^{12\bar{1}}+t_{12}\varphi^{12\bar{2}})+
  a_{23}(t_{21}\varphi^{12\bar{1}}+t_{22}\varphi^{12\bar{2}})\\
  ={}&(a_{13}t_{11}+a_{23}t_{21})\varphi^{12\bar{1}}
  +(a_{13}t_{12}+a_{23}t_{22})\varphi^{12\bar{2}};
  \end{align*}
  \item $\sigma_t\in\ker d_{\rho_t}$ iff
   \begin{equation}\label{a_{23}}
\left\{
\begin{array}{rcl}
a_{13}t_{11}+a_{23}t_{21} &=& 0 \\[5pt]
a_{13}t_{12}+a_{23}t_{22} &=& 0.
\end{array}
\right.
\end{equation}
So $\dim V_{BC,t}^{2,0}=3-\textrm{rank}~\tau$ for any $t\in \mathcal{B}$;
  \item $\dim H_{BC}^{2,0}(X_t)=\dim H_{BC}^{2,0}(X)-v_{BC,t}^{2,0}=\dim
      V_{BC,t}^{2,0}=3-\textrm{rank}~\tau$ for any $t\in \mathcal{B}$.
\end{itemize}

For $(p,q)=(2,2)$. Let $\sigma_0 =\sum a_{ij\overline{kl}}\varphi^{ij\overline{kl}}\in
\mathcal{H}_{BC}^{2,2}(X)$, we have
\[
\mathcal{L}_{\phi_1}^{1,0}\sigma_0=(t_{12}a_{13\overline{13}} +
t_{22}a_{23\overline{13}}-t_{11}a_{13\overline{23}} -t_{21}a_{23\overline{23}})
\varphi^{12\overline{123}},
\]
and
\[
\theta_1\sigma_0 =
\bigl(\Gamma_{12}^1a_{23\overline{13}}+\Gamma_{21}^1a_{13\overline{23}}
-\Gamma_{11}^1a_{23\overline{23}}-
\Gamma_{22}^1a_{13\overline{13}}\bigr)\varphi^{123\overline{12}}
\]
which implies
\[
A_1\sigma_0=\big((\p\pb)^*\p+ (\pb^*\p)\p^*+ \pb^*
\big)\mathcal{L}_{\phi_1}^{1,0}\sigma_0- \big( (\pb^*\p)^*\pb^*+ \p^*
\big)\theta_1\sigma_0
=0,
\]
where we have used the fact that
$\varphi^{12\overline{123}}\in\ker\pb^*\cap\ker\p\cap\ker(\pb^*\p)\p^*$ and
$\varphi^{123\overline{12}}\in\ker\p^*\cap\ker(\pb^*\p)^*\pb^*$. As a result,
\[
\sigma_1=G_{BC}A_1\sigma_0=0.
\]
Next, since $\mathcal{L}_{\phi_2}^{1,0}\sigma_0=0$ and $\theta_2\varphi^3
=-f_2\varphi^{12}, \theta_2\bar{\varphi}^3=0\Longrightarrow\theta_2\sigma_0=0$, we get
\[
A_2\sigma_0=\big((\p\pb)^*\p+ (\pb^*\p)\p^*+ \pb^*
\big)\mathcal{L}_{\phi_2}^{1,0}\sigma_0- \big( (\pb^*\p)^*\pb^*+ \p^*
\big)\theta_2\sigma_0
=0,
\]
and
\[
\sigma_2=G_{BC}A_2\sigma_0+G_{BC}A_1\sigma_1=0.
\]
In general, since $\mathcal{L}_{\phi_k}^{1,0}\sigma_0=0$ and $A_k\sigma_0=0$ for
$k\geq3$, we get inductively that $\sigma_k=\sum_jG_{BC}A_j\sigma_{k-j}=0$ for all
$k\geq1$. It follows that
\begin{itemize}
  \item $\sigma_t=\sigma_0$ for any $t\in \mathcal{B}$ and
  \begin{align*}
  d_{\rho_t}\sigma_t={}&d_{\rho_t}\sigma_0\\
  ={}&\bigl(t_{21}a_{23\overline{23}} + t_{11}a_{13\overline{23}} -
  t_{22}a_{23\overline{13}} -
  t_{12}a_{13\overline{13}}\bigr)\varphi^{12\overline{123}} \\
&\quad + \bigl(\Gamma_{21}a_{13\overline{23}} +
\Gamma_{12}a_{23\overline{13}}-\Gamma_{11}a_{23\overline{23}}  -
\Gamma_{22}a_{13\overline{13}}\bigr)\varphi^{123\overline{12}};
  \end{align*}
  \item $\sigma_t\in\ker d_{\rho_t}$ iff
\[
\underbrace{\begin{pmatrix}
-t_{12} & t_{11} & -t_{22} & t_{21}\\
-\Gamma_{22} & \Gamma_{21} & \Gamma_{12} & -\Gamma_{11}
\end{pmatrix}}_{:=\Theta}
\begin{pmatrix}
a_{13\overline{13}}\\
a_{13\overline{23}}\\
a_{23\overline{13}}\\
a_{23\overline{23}}
\end{pmatrix}
=
\begin{pmatrix}
0\\
0
\end{pmatrix}.
\]
So $\dim V_{BC,t}^{2,2}=8-\textrm{rank}~\Theta$;
  \item $\dim H_{BC}^{2,2}(X_t)=\dim
      H_{BC}^{2,2}(X)-v_{BC,t}^{2,2}-v_{A,t}^{1,1}=8-\textrm{rank}~\Theta-v_{A,t}^{1,1}$.
\end{itemize}

To determine $v_{A,t}^{1,1}$, we need to consider canonical real analytic Aeppli
deformations in the case that $(p,q)=(1,1)$. Recall that
\[
\mathcal{H}_{A}^{1,1}(X)=\mathbb{C}\{\varphi^{1\bar{1}},\varphi^{1\bar{2}},\varphi^{1\bar{3}},
\varphi^{2\bar{1}},\varphi^{2\bar{2}},\varphi^{2\bar{3}},
\varphi^{3\bar{1}},\varphi^{3\bar{2}}\},
\]
and
\begin{align*}
V_{A,t}^{p,q}=
\left\{\sigma_0\in\mathcal{H}_{A}^{p,q}(X) \;\middle|\;
\begin{gathered}
\sigma_t\in\ker(\p+\theta_t)\pb_{\phi(t)},\\
\sigma_t=\sigma_0-
G_{A}(\p\bar{\p})^*(\theta_t\pb_{\phi(t)}-\p i_{\phi(t)}\p)\sigma_t
\end{gathered}
\right\}.
\end{align*}
We write $D_t=\theta_t\pb_{\phi(t)}-\p i_{\phi(t)}\p=\sum_{j\geq1}D_j$. Let $\sigma_0
=\sum a_{i\bar{j}}\varphi^{i\bar{j}}\in\mathcal{H}_{A}^{1,1}(X)$, we have
\[
\p i_{\phi_1}\p\sigma_0=\p\mathcal{L}_{\phi_1}^{1,0}\sigma_0=
\p\Big(a_{3\bar{1}}(t_{22}\varphi^{1\overline{12}}-t_{12}\varphi^{2\overline{12}})
+a_{3\bar{2}}(t_{11}\varphi^{2\overline{12}}-t_{21}\varphi^{1\overline{12}})\Big)=0,
\]
and
\[
\theta_1\pb\sigma_0 = \theta_1(a_{1\bar{3}}\varphi^{1\overline{12}}
+a_{2\bar{3}}\varphi^{2\overline{12}})=0
\]
which implies
\[
D_1\sigma_0=(\theta_1\pb-\p i_{\phi_1}\p)\sigma_0=0\Longrightarrow
\sigma_1=-G_{A}(\p\bar{\p})^*D_1\sigma_0=0.
\]
Next, since $\mathcal{L}_{\phi_2}^{1,0}\sigma_0=0$ and
$\theta_2\varphi^{1\overline{12}} =0,
\theta_2\varphi^{2\overline{12}}=0\Longrightarrow\theta_2\pb\sigma_0=0$, we get
\[
D_2\sigma_0=(\theta_2\pb-\theta_1\mathcal{L}_{\phi_1}^{1,0}-\p i_{\phi_2}\p)\sigma_0
=0,
\]
and
\[
\sigma_2=-G_{A}(\p\bar{\p})^*(D_2\sigma_0+D_1\sigma_1)=0.
\]
In general, since $\mathcal{L}_{\phi_k}^{1,0}\sigma_0=0$ and $D_k\sigma_0=0$ for
$k\geq3$, we get inductively that
$\sigma_k=-\sum_jG_{A}(\p\bar{\p})^*D_j\sigma_{k-j}=0$ for all $k\geq1$. It follows
that
\begin{itemize}
  \item $\sigma_t=\sigma_0$ and
  $(\p+\theta_t)\pb_{\phi(t)}\sigma_t=0$ for any $t\in \mathcal{B}$;
\item $\dim V_{A,t}^{1,1}=8\Longrightarrow v_{A,t}^{1,1}=0$ for any $t\in
    \mathcal{B}$;
  \item $\dim
      H_{BC}^{2,2}(X_t)=8-\textrm{rank}~\Theta-v_{A,t}^{1,1}=8-\textrm{rank}~\Theta$.
\end{itemize}

\begin{lemma}\label{lem-gamma-sigma}
We have
\begin{equation*}
\dim H_{BC}^{2,2}(X_t)=8-\textrm{rank}~\Theta
=\begin{cases}
8, & (t_{11},t_{12},t_{21},t_{22})=0,\\
7, & L_1=\cdots=L_6=0,\ (t_{11},t_{12},t_{21},t_{22})\neq0,\\
6, & \text{otherwise},
\end{cases}
\end{equation*}
where $L_2=\overline{L_1}$, $L_6=\overline{L_5}$, $L_3=\overline{L_3},
L_4=\overline{L_4}$ and
\begin{equation*}
L_1=\bar t_{11}t_{12}+\bar t_{12}t_{22},\quad
L_3=\bar t_{12}t_{21}-\bar t_{21}t_{12},\quad
L_4=|t_{11}|^{2}-|t_{22}|^{2},\quad
L_5=\bar t_{11}t_{21}+\bar t_{21}t_{22}.
\end{equation*}
\end{lemma}
\begin{proof}
It follows from \eqref{eq:rhotphit} that $\rho_t\bar\varphi=B\bar\varphi_t$ and
\[
\rho_t^{-1}
\begin{pmatrix}
\varphi_t \\
\bar{\varphi}_t
\end{pmatrix}
=
\begin{pmatrix}
I & 0\\
0 & B^{-1}
\end{pmatrix}
\begin{pmatrix}
\varphi \\
\bar{\varphi}
\end{pmatrix}.
\]
Hence, $\rho_t^{-1}\varphi_t^{\overline{i}}=\sum_{k}(B^{-1})^i_k\varphi^{\bar{k}}$ and
$\rho_t^{-1}\varphi_t^{\overline{12}}=\Delta\varphi^{\overline{12}}$. As a result,
\[
d_{\rho_t}\bar\varphi=\rho_t^{-1}dB\bar{\varphi}_t=B\rho_t^{-1}d\bar{\varphi}_t
=B\rho_t^{-1}
\begin{pmatrix}
0 \\
0 \\
d\bar{\varphi}_t^3
\end{pmatrix}
\]
and in particular,
\begin{align*}
d_{\rho_t}\bar\varphi^3
={}&\dfrac{1}{1-|D|^2}\rho_t^{-1}(\overline{\sigma_{12}}\varphi_t^{\overline{12}}+
\sum_{i,j=1,2}\overline{\sigma_{i\bar{j}}}\varphi_t^{\bar{i}j})\\
={}&\dfrac{1}{1-|D|^2}\Big(\Delta\overline{\sigma_{12}}\varphi^{\overline{12}}+
\sum_{i,j,k}(B^{-1})^i_k\overline{\sigma_{i\bar{j}}}\varphi^{\bar{k}j}\Big)\\
={}&
-\bar\varphi^{12}
+\Gamma_{11}\,
 \varphi^{1\bar{1}}
+\Gamma_{12}\,
 \varphi^{1\bar{2}}
 +
\Gamma_{21}\,
 \varphi^{2\bar{1}}
+\Gamma_{22}\,
 \varphi^{2\bar{2}}.
\end{align*}
We see that
\[
\Gamma_{jk}=-\frac{1}{1-|D|^{2}}\sum_{i=1}^{2}(B^{-1})^i_k
\overline{\sigma_{i\bar{j}}},\quad j,k=1,2.
\]
Set
\[
S(t)
:=
\begin{pmatrix}
\overline{\sigma_{1\bar{1}}}
&
\overline{\sigma_{2\bar{2}}}
&
\overline{\sigma_{1\bar{2}}}
&
\overline{\sigma_{2\bar{1}}}
\\[2pt]
\sigma_{1\bar{1}}
&
\sigma_{2\bar{2}}
&
\sigma_{2\bar{1}}
&
\sigma_{1\bar{2}}
\end{pmatrix}.
\]
and
\[
L(t)
:=
\begin{pmatrix}
0 & 1 \\[4pt]
\dfrac{1}{1-|D|^{2}} & 0
\end{pmatrix}
\quad
R(t)
:=
\begin{pmatrix}
p_{11} & 0       & -p_{12} & 0       \\
0      & -p_{21} & 0        & p_{22} \\
0      & -p_{11} & 0        & p_{12} \\
p_{21} & 0       & -p_{22} & 0
\end{pmatrix}.
\]
Then the following holds:
\[
\Theta=L(t)\cdot S\cdot R(t),
\]
where $L(t), R(t)$ are invertible for small $t$. Therefore,
$\textrm{rank}~\Theta=\textrm{rank}~S$. Moreover, by using Remark \ref{rk:rzext}, the
six $2\times2$ minors $m_{ij}$ of $S$ are listed as follows
\begin{align*}
m_{12}=&\frac{(1-|D|^{2})\,L_3}{\Delta^{2}},\quad
m_{13}=-\frac{(1-|D|^{2})\,L_6}{\Delta^{2}},\quad
m_{14}=\frac{(1-|D|^{2})\,L_5}{\Delta^{2}},\\
m_{23}=&\frac{(1-|D|^{2})\,L_2}{\Delta^{2}},\quad
m_{24}=-\frac{(1-|D|^{2})\,L_1}{\Delta^{2}},\quad
m_{34}=-\frac{(1-|D|^{2})\,L_4}{\Delta^{2}}.
\end{align*}
\end{proof}
In summary, we have the following
\begin{theorem}\label{thm-iwasawa-jump-loci}
The nontrivial Bott-Chern cohomology jump loci of $\pi$ are
\begin{equation*}
 J^{2,2}_{\textrm{BC},l}(\pi)
 =\begin{cases}
 \mathcal{B},&l\leq6,\\
 \{t\in\mathcal{B}\mid L_1=L_3=L_4=L_5=0\},&l=7,\\
 \{t\in\mathcal{B}\mid(t_{11},t_{12},t_{21},t_{22})=0\},&l=8,\\
 \varnothing,&l\geq9,
 \end{cases}
\end{equation*}
and
\begin{equation*}
 J^{2,0}_{\textrm{BC},l}(\pi)
 =J^{0,2}_{\textrm{BC},l}(\pi)
 =\begin{cases}
 \mathcal{B},&l\leq1,\\
 \{t\in\mathcal{B}\mid D=0\},&l=2,\\
 \{t\in\mathcal{B}\mid (t_{11},t_{12},t_{21},t_{22})=0 \},&l=3,\\
 \varnothing,&l\geq4.
 \end{cases}
\end{equation*}
\end{theorem}

\bibliographystyle{alpha}
\bibliography{reference}

@Article{ADT16,
author="Angella, D. and Dloussky, G. and Tomassini, A.",
title="On {Bott--Chern} cohomology of compact complex surfaces",
journal="Ann. Mat. Pura Appl. (4)",
year="2016",
volume="195",
number="1",
pages="199--217",
issn="1618-1891",
doi="10.1007/s10231-014-0458-7",
url="https://doi.org/10.1007/s10231-014-0458-7"
}

@article{AK17a,
  title={{Bott--Chern} cohomology of solvmanifolds},
  author={Angella, D. and  Kasuya, H.},
  journal={Ann. Global Anal. Geom.},
  volume={52},
  number={4},
  pages={363-411},
  year={2017},
}

@article{AK17b,
  title={Cohomologies of deformations of solvmanifolds and closedness of some properties},
  author={Angella, D. and Kasuya, H.},
  journal={North-West. Eur. J. Math.},
  volume={3},
  pages={75-105},
  year={2017},
}

@Article{Ang13,
author="Angella, D.",
title="The Cohomologies of the {Iwasawa} Manifold and of Its Small Deformations",
journal="J. Geom. Anal.",
year="2013",
volume="23",
number="3",
pages="1355--1378",
doi="10.1007/s12220-011-9291-z",
url="https://doi.org/10.1007/s12220-011-9291-z",
}

@article{AT13,
  title={On the $\partial\overline{\partial}$-lemma and {Bott--Chern} cohomology},
  author={Angella, D. and Tomassini, A.},
  journal={Invent. Math.},
  volume={192},
  number={1},
  pages={71-81},
  year={2013},
}

@book{Ang14,
  author    = {Angella, D.},
  title     = {Cohomological Aspects in Complex Non-K{\"a}hler Geometry},
  series    = {Lecture Notes in Mathematics},
  volume    = {2095},
  publisher = {Springer},
  year      = {2014},
  doi       = {10.1007/978-3-319-02441-7}
}

@article{AT15b,
  title={Inequalities {\'a} la {Fr\"olicher} and cohomological decompositions},
  author={Angella, D. and Tomassini, A.},
  journal={J. Noncommut. Geom.},
  volume={9},
  number={2},
  pages={505-542},
  year={2015},
}

@article {AU17,
    AUTHOR = {Angella, D. and Ugarte, L.},
     TITLE = {On small deformations of balanced manifolds},
   JOURNAL = {Differential Geom. Appl.},
  FJOURNAL = {Differential Geometry and its Applications},
    VOLUME = {54},
      YEAR = {2017},
     PAGES = {464--474},
       DOI = {10.1016/j.difgeo.2017.07.010},
}

@article{BF84,
  author = {Bingener, J. and Flenner, H.},
  title = {Constructible and quasiconstructible sheaves on analytic spaces},
  journal = {Abh. Math. Sem. Univ. Hamburg},
  volume = {54},
  pages = {119--139},
  year = {1984},
  doi = {10.1007/BF02941447},
}

@incollection{BF93,
  author = {Bingener, J. and Flenner, H.},
  title = {On the Fibers of Analytic Mappings},
  booktitle = {Complex Analysis and Geometry},
  editor = {Ancona, V. and Silva, A.},
  series = {The University Series in Mathematics},
  pages = {45--101},
  publisher = {Springer},
  address = {Boston, MA},
  year = {1993},
  doi = {10.1007/978-1-4757-9771-8_2},
}

@article {Bin83,
    AUTHOR = {Bingener, J.},
     TITLE = {On deformations of {K\"ahler} spaces. {I}},
   JOURNAL = {Math. Z.},
  FJOURNAL = {Mathematische Zeitschrift},
    VOLUME = {182},
      YEAR = {1983},
    NUMBER = {4},
     PAGES = {505--535},
}

@article{BW15b,
author={Budur, N. and Wang, B.},
title={Cohomology jump loci of quasi-projective varieties},
volume={48},
number={1},
journal={Ann. Sci. \'Ec. Norm. Sup\'er. (4)},
year={2015},
pages={227--236}
}

@article{Cle05,
    AUTHOR = {Clemens, H.},
     TITLE = {Geometry of formal {K}uranishi theory},
   JOURNAL = {Adv. Math.},
  FJOURNAL = {Advances in Mathematics},
    VOLUME = {198},
      YEAR = {2005},
    NUMBER = {1},
     PAGES = {311--365},
}

@article {COUV16,
    AUTHOR = {Ceballos, M. and Otal, A. and Ugarte, L. and Villacampa, R.},
     TITLE = {Invariant complex structures on 6-nilmanifolds:
              classification, {F}r\"{o}licher spectral sequence and special
              {H}ermitian metrics},
   JOURNAL = {J. Geom. Anal.},
  FJOURNAL = {Journal of Geometric Analysis},
    VOLUME = {26},
      YEAR = {2016},
    NUMBER = {1},
     PAGES = {252--286},
}

@article{DGMS75,
  title={Real homotopy theory of {K\"ahler} manifolds},
  author={Deligne, P. and Griffiths, P. and Morgan, J. and Sullivan, D.},
  journal={Invent. Math.},
  volume={29},
  number={3},
  pages={245--274},
  year={1975},
}

@article {Fla20,
    AUTHOR = {Flavi, C.},
     TITLE = {On the {F}r\"{o}licher spectral sequence of the {I}wasawa
              manifold and its small deformations},
   JOURNAL = {Riv. Math. Univ. Parma (N.S.)},
  FJOURNAL = {Rivista di Matematica della Universit\`a di Parma. New Series.
              A Journal of Pure and Applied Mathematics},
    VOLUME = {11},
      YEAR = {2020},
    NUMBER = {2},
     PAGES = {283--292},
}

@article {GL87,
    AUTHOR = {Green, M. and Lazarsfeld, R.},
     TITLE = {Deformation theory, generic vanishing theorems,
     and some conjectures of {Enriques, Catanese and Beauville}},
   JOURNAL = {Invent. Math.},
    VOLUME = {90},
      YEAR = {1987},
     PAGES = {389--407},
}

@article {GL91,
    AUTHOR = {Green, M. and Lazarsfeld, R.},
     TITLE = {Higher obstructions to deforming cohomology groups of line bundles},
   JOURNAL = {J. Amer. Math. Soc.},
    VOLUME = {4},
      YEAR = {1991},
     PAGES = {87--103},
}

@article{Gra60,
  author = {Grauert, H.},
  title = {Ein {Theorem} der analytischen {Garbentheorie} und die {Modulr\"aume} komplexer {Strukturen}},
  journal = {Inst. Hautes \'Etudes Sci. Publ. Math.},
  volume = {5},
  year = {1960},
  pages = {5--64},
  doi = {10.1007/BF02684746},
}

@article{HX26,
  author  = {Hu, Y. and Xia, W.},
  title   = {The Structure of Deformed Double Complexes and Decomposition of Double Complexes in Holomorphic Families},
  journal = {Adv. Math. (China)},
  volume  = {55},
  number  = {4},
  pages   = {851--873},
  year    = {2026},
  doi     = {10.11845/sxjz.2024188b}
}

@article {HX25,
    AUTHOR = {Hu, Y. and Xia, W.},
     TITLE = {Deformed {A}eppli cohomology: canonical deformations and jumping formulas},
   JOURNAL = {Canad. J. Math.},
      YEAR = {2025},
     PAGES = {1--34},
      NOTE = {First View},
       DOI = {10.4153/S0008414X2510117X},
       URL = {https://doi.org/10.4153/S0008414X2510117X},
}

@book{Kod86,
  title={Complex Manifolds and Deformation of Complex Structures},
  author={Kodaira, K.},
  publisher={Springer-Verlag},
  year={1986},
}

@article{KS58,
AUTHOR = {Kodaira, K. and Spencer, D. C.},
     TITLE = {On deformations of complex analytic structures. {I}, {II}},
   JOURNAL = {Ann. of Math. (2)},
    VOLUME = {67},
      YEAR = {1958},
     PAGES = {328--466},
}

@book{Kur62EDS,
  title={Lectures on Exterior Differential Systems},
  author={Kuranishi, M.},
  note={Notes by M. K. Venkatesha Murthy},
  publisher={Tata Institute of Fundamental Research},
  address={Bombay},
  year={1962},
  url={https://mathweb.tifr.res.in/Documents/Publications/Lectures/tifr25.pdf},
}

@book{Lee13,
  author={Lee, J. M.},
  title={Introduction to Smooth Manifolds},
  series={Graduate Texts in Mathematics},
  volume={218},
  edition={2nd},
  publisher={Springer},
  address={New York},
  year={2013},
  doi={10.1007/978-1-4419-9982-5},
  url={https://doi.org/10.1007/978-1-4419-9982-5},
}

@article{Rui86,
  author={Ruiz, J. M.},
  title={Basic Properties of Real Analytic and Semianalytic Germs},
  journal={Publ. Math. Rennes},
  volume={4},
  pages={29--51},
  year={1986},
  url={https://www.numdam.org/article/PSMIR_1986___4_29_0.pdf},
}

@article{CQ03,
  author={Candel, A. and Quiroga-Barranco, R.},
  title={Gromov's Centralizer Theorem},
  journal={Geom. Dedicata},
  volume={100},
  number={1},
  pages={123--155},
  year={2003},
  doi={10.1023/A:1025892501271},
  url={https://doi.org/10.1023/A:1025892501271},
}

@article {LY15,
    AUTHOR = {Lin, J. and Ye, X.},
     TITLE = {Dimension jumps in {Bott--Chern} and {A}eppli cohomology groups},
   JOURNAL = {Pacific J. Math.},
  FJOURNAL = {Pacific Journal of Mathematics},
    VOLUME = {273},
      YEAR = {2015},
    NUMBER = {2},
     PAGES = {461--482},
}

@incollection {LZ20,
    AUTHOR = {Liu, K. and Zhu, S.},
     TITLE = {Global methods of solving equations on manifolds},
 BOOKTITLE = {Surveys in Differential Geometry 2018. {D}ifferential
              Geometry, {C}alabi-{Y}au Theory, and General Relativity},
    SERIES = {Surv. Differ. Geom.},
    VOLUME = {23},
     PAGES = {241--276},
 PUBLISHER = {Int. Press},
   ADDRESS = {Boston, MA},
      YEAR = {2020},
}

@article{Ma05,
    author={Manetti, M.},
     TITLE = {Lectures on deformations of complex manifolds (deformations
              from differential graded viewpoint)},
   JOURNAL = {Rend. Mat. Appl. (7)},
    VOLUME = {24},
      YEAR = {2004},
    NUMBER = {1},
     PAGES = {1--183},
}

@book{MK71,
  title={Complex Manifolds},
  author={Morrow, J. and Kodaira, K.},
   NOTE = {Reprint of the 1971 edition with errata},
 PUBLISHER = {AMS Chelsea Publishing, Providence, RI},
      YEAR = {2006},
}

@article{Nak75,
  title={Complex parallelisable manifolds and their small deformations},
  author={Nakamura, I.},
  journal={J. Differential Geom.},
  volume={10},
  number={1},
  pages={85-112},
  year={1975},
}

@article{Pop15,
  title={Aeppli cohomology classes associated with {G}auduchon metrics on compact complex manifolds},
  author={Popovici, D.},
  journal = {Bull. Soc. Math. France},
  volume = {143},
  year = {2015},
  number = {4},
  pages = {763--800}
}

@article{Pop14,
  title={Deformation openness and closedness of various classes of compact complex manifolds; Examples},
  author={Popovici, D.},
  journal={Ann. Sc. Norm. Super. Pisa Cl. Sci. (5)},
  volume={13},
  number={2},
  pages={255-305},
  year={2014},
}

@article {PSU21,
    AUTHOR = {Popovici, D. and Stelzig, J. and Ugarte, L.},
     TITLE = {Higher-page {B}ott--{C}hern and {A}eppli cohomologies and applications},
   JOURNAL = {J. Reine Angew. Math.},
  FJOURNAL = {Journal f\"{u}r die Reine und Angewandte Mathematik. [Crelle's
              Journal]},
    VOLUME = {777},
      YEAR = {2021},
     PAGES = {157--194},
}

@article {PT20,
    AUTHOR = {Piovani, R. and Tomassini, A.},
     TITLE = {Aeppli Cohomology and {G}auduchon Metrics},
   JOURNAL = {Complex Anal. Oper. Theory},
    VOLUME = {14},
      YEAR = {2020},
     NUMBER = {1},
     PAGES = {Paper No. 22, 15},
       DOI = {10.1007/s11785-020-00984-6},
}

@article{RZ15,
title = "Extension formulas and deformation invariance of {Hodge} numbers",
journal = "C. R. Math. Acad. Sci. Paris",
volume = "353",
number = "11",
pages = "979-984",
year = "2015",
doi = "https://doi.org/10.1016/j.crma.2015.09.004",
author = "Q. Zhao and S. Rao",
}

@article{RWZ19,
 title={On local stabilities of $p$-{K\"ahler} structures},
 volume={155},
 DOI={10.1112/S0010437X19007085},
 number={3},
 journal={Compos. Math.},
 publisher={London Mathematical Society},
 author={Rao, S. and Wan, X. and Zhao, Q.},
 year={2019},
 pages={455-483}
}

@article{RWZ21,
 title={Power series proofs for local stabilities of {K\"ahler} and balanced structures with mild $\partial\bar{\partial}$-lemma},
 DOI={10.1017/nmj.2021.4},
 journal={Nagoya Math. J.},
 volume={246},
 author={Rao, S. and Wan, X. and Zhao, Q.},
 year={2022},
 pages={305--354}
}

@Article{RZ18,
author="Rao, S. and Zhao, Q.",
title="Several Special Complex Structures and Their Deformation Properties",
journal="J. Geom. Anal.",
year="2018",
volume="28",
number="4",
pages="2984--3047",
issn="1559-002X",
doi="10.1007/s12220-017-9944-7",
url="https://doi.org/10.1007/s12220-017-9944-7"
}

@article{RZ22,
  title = {On extension of closed complex (basic) differential forms: (basic) {Hodge} numbers and (transversely) $p$-{K}\"ahler structures},
  author = {Rao, S. and Zhang, R.},
  journal = {Ann. Mat. Pura Appl. (4)},
  volume = {205},
  number = {1},
  pages = {425--482},
  year = {2026},
  doi = {10.1007/s10231-025-01610-y},
}

@article{RZ24,
  title={$\partial \overline{\partial }$-Lemma and Double Complex},
  author={Rao, S. and Zou, Y.},
  journal={Commun. Math. Stat.},
  volume={14},
  number={5},
  pages={803--844},
  year={2026},
  doi={10.1007/s40304-024-00400-x},
  url={https://doi.org/10.1007/s40304-024-00400-x},
}

@unpublished{Sch07,
  title={Autour de la cohomologie de {Bott--Chern}},
  author={Schweitzer, M.},
  note={Pr{\'e}publication de l'Institut Fourier no.~703, arXiv:0709.3528v1 [math.AG]},
  year={2007},
  url={https://arxiv.org/abs/0709.3528},
}

@article{Sim92,
  title={Higgs bundles and local systems},
  author={Simpson, C. T.},
  journal={{Inst. Hautes \'Etudes Sci. Publ. Math.}},
  volume={75},
  pages={5-95},
  year={1992},
}

@article{Siu71,
  author = {Siu, Y.-T.},
  title = {Dimensions of sheaf cohomology groups under holomorphic deformation},
  journal = {Math. Ann.},
  volume = {192},
  year = {1971},
  pages = {203--215},
}

@incollection{Suc16,
  author    = {Suciu, A. I.},
  title     = {Around the Tangent Cone Theorem},
  booktitle = {Configuration Spaces},
  editor    = {Callegaro, F. and Cohen, F. and De Concini, C.
               and Feichtner, E. and Gaiffi, G. and Salvetti, M.},
  series    = {Springer INdAM Series},
  volume    = {14},
  pages     = {1--39},
  publisher = {Springer},
  address   = {Cham},
  year      = {2016},
}

@book{Voi02I,
  AUTHOR = {Voisin, C.},
     TITLE = {Hodge Theory and Complex Algebraic Geometry. {I}},
    SERIES = {Cambridge Studies in Advanced Mathematics},
    VOLUME = {76},
      NOTE = {Translated from the French original by Leila Schneps},
 PUBLISHER = {Cambridge University Press, Cambridge},
      YEAR = {2002},
}

@book {Wu06,
    AUTHOR = {Wu, C.-C.},
     TITLE = {On the Geometry of Superstrings with Torsion},
      NOTE = {Thesis (Ph.D.)--Harvard University},
 PUBLISHER = {ProQuest LLC, Ann Arbor, MI},
      YEAR = {2006},
     PAGES = {60},
}

@article {Xia22,
    AUTHOR = {Xia, W.},
     TITLE = {Deformations of {Dolbeault} cohomology classes},
   JOURNAL = {Math. Z.},
     VOLUME = {300},
      YEAR = {2022},
     PAGES = {2931--2973},
}

@article {Xia19dBC,
    AUTHOR = {Xia, W.},
     TITLE = {On the deformed {Bott--Chern} cohomology},
   JOURNAL = {J. Geom. Phys.},
    VOLUME = {166},
      YEAR = {2021},
     PAGES = {Paper No. 104250, 19},
       DOI = {10.1016/j.geomphys.2021.104250},
}

@article{Yeu23,
  author = {Yeung, S.-K.},
  title = {Semi-continuity in real analytic families},
  journal = {J. Math. Pures Appl. (9)},
  volume = {175},
  year = {2023},
  pages = {269--280},
  doi = {10.1016/j.matpur.2023.05.009},
}

@article{ATV19,
  author = {Angella, D. and Tomassini, A. and Verbitsky, M.},
  title = {On non-{K\"a}hler degrees of complex manifolds},
  journal = {Adv. Geom.},
  volume = {19},
  number = {1},
  year = {2019},
  pages = {65--69},
  doi = {10.1515/advgeom-2018-0026},
}

@article{UV15,
  author = {Ugarte, L. and Villacampa, R.},
  title = {Balanced {Hermitian} geometry on $6$-dimensional nilmanifolds},
  journal = {Forum Math.},
  volume = {27},
  number = {2},
  pages = {1025--1070},
  year = {2015},
}

@unpublished{LinYe23,
  author = {Lin, J. and Ye, X.},
  title = {Dolbeault Type Cohomology Groups of Infinitesimal Deformations and Their Applications},
  note = {Preprint, arXiv:2304.10355 [math.AG]},
  year = {2023},
  url = {https://arxiv.org/abs/2304.10355},
}
\end{document}